\documentclass[12pt,reqno]{amsart}
\usepackage[a4paper]{geometry}
\usepackage{hyperref}
\usepackage{amssymb,amsmath,amsthm,enumerate}
\usepackage[section]{placeins}

\DeclareMathOperator{\Dom}{Dom}
\DeclareMathOperator{\Ker}{Ker}
\DeclareMathOperator{\clos}{clos}
\DeclareMathOperator{\Tr}{Tr}
\DeclareMathOperator{\Span}{span}

\newcommand{\abs}[1]{\lvert#1\rvert}
\newcommand{\norm}[1]{\lVert#1\rVert}
\newcommand{\jap}[1]{\langle#1\rangle}
\newcommand{\Jap}[1]{\left\langle#1\right\rangle}

\newcommand{\bbR}{{\mathbb R}}
\newcommand{\bbC}{{\mathbb C}}
\newcommand{\bbS}{{\mathbb S}}
\newcommand{\bbT}{{\mathbb T}}
\newcommand{\bbZ}{{\mathbb Z}}

\newcommand{\bu}{\mathbf{u}}

\newcommand{\calE}{\mathcal{E}}
\newcommand{\calL}{\mathcal{L}}
\newcommand{\calM}{\mathcal{M}}
\newcommand{\calU}{\mathcal{U}}
\newcommand{\calH}{\mathcal{H}}

\newcommand{\1}{\mathbf{1}}
\newcommand{\dd}{\mathrm d}
\newcommand{\ii}{\mathrm i}
\newcommand{\ee}{\mathrm e}

\numberwithin{equation}{section}

\theoremstyle{plain}
\newtheorem{theorem}{\bf Theorem}[section]
\newtheorem{lemma}[theorem]{\bf Lemma}
\newtheorem{proposition}[theorem]{\bf Proposition}
\newtheorem{corollary}[theorem]{\bf Corollary}

\theoremstyle{remark}
\newtheorem*{remark*}{\bf Remark}

\newcommand{\eps}{\varepsilon}

\begin{document}

\title[Singularity formation in integrable PDE]{Singularity formation in integrable PDE: a spectral-theoretic perspective}

\author{Patrick G\'erard}
\address{Universit\'e Paris-Saclay, Laboratoire de Math\'ematiques d'Orsay, CNRS, UMR 8628, France}
\email{patrick.gerard@universite-paris-saclay.fr}

\author{Alexander Pushnitski}
\address{Department of Mathematics, King's College London, Strand, London, WC2R~2LS, U.K.}
\email{alexander.pushnitski@kcl.ac.uk}

\date{16 December 2026}



\begin{abstract}
We survey and compare the dynamics of three integrable equations on the
unit circle: Benjamin--Ono (BO), Calogero--Sutherland (CS)
and Burgers (Bu), the latter viewed as the zero-dispersion limit of (BO). A
distinctive feature of these equations is that their Lax operators act on the
Hardy space and satisfy simple commutation relations with the shift operator. As
a consequence, explicit formulas for the solutions have been discovered in
recent years; these formulas are operator-theoretic in nature and involve the
Lax operator of the initial data.

The (BO) and defocusing (CS) equations enjoy global existence of solutions for any
smooth initial data, while the focusing (CS) and (Bu) equations may develop
singularities in finite time. We relate singularity formation to a question of spectral theory: the analysis of the unitary part of a natural isometry built from the shift operator and the Lax operator. We show that this unitary part is trivial for (BO) and defocusing (CS), finite-dimensional for focusing (CS) and absolutely continuous for (Bu), reflecting the different nature of singularity formation in these equations. Our main tool is an abstract result which we establish in this paper, the \emph{dimension estimate}: it bounds the dimension of the unitary subspace of an isometry in terms of its commutator with a lower semi-bounded self-adjoint operator (in our applications, the Lax operator). 
\end{abstract}

\maketitle

%%%%%%%%%%%%%%%%%%%%%%%%%%%%%%%%%%%%%%
%%%%%%%%%%%%%%%%%%%%%%%%%%%%%%%%%%%%%%
\section{Introduction}\label{sec:x}
%%%%%%%%%%%%%%%%%%%%%%%%%%%%%%%%%%%%%%
%%%%%%%%%%%%%%%%%%%%%%%%%%%%%%%%%%%%%%

\subsection{Overview}\label{sec:x1}
The purpose of this work is to review and compare some aspects of dynamics for the following three nonlinear integrable PDEs on the unit circle:

\begin{itemize}
\item
The Benjamin--Ono (BO) equation:
\begin{equation}
\partial_t u+\partial_x(u^2)=\partial_x\abs{D}u, 
\tag{BO}
\label{eq:x1}
\end{equation}
where $D=-\ii\partial_x$ and $u=u(t,x)$ is real-valued. 
\item
The Calogero--Sutherland (CS$\pm$) derivative nonlinear Schr\"odinger equation
\begin{equation}
\ii \partial_t u+\partial_{x}^2u\pm(D+\abs{D})(\abs{u}^2)u=0,
\tag{CS$\pm$}
\label{eq:x2}
\end{equation}
where $u=u(t,x)$ is complex-valued. The version with the sign ``$+$'' is known as the focusing case, and the one with ``$-$'' as the defocusing case. 
\item
The Burgers (Bu) equation 
\begin{equation}
\partial_t u+\partial_x (u^2)=0,
\tag{Bu}
\label{eq:x3}
\end{equation}
interpreted as the zero-dispersion limit of the (BO) equation, i.e. 
\begin{equation}
\partial_t u+\partial_x(u^2)=\eps\partial_x\abs{D}u, \quad \eps\to0,
\label{eq:x4}
\end{equation}
and $u=u(t,x)$ is real-valued. 
\end{itemize}
In all three equations, the spatial variable $x$ lies on the unit circle $\bbT=\bbR/2\pi\bbZ$; in Section~\ref{sec:f} we will say a few words about the case of $x\in\bbR$. We write $u_0(x)=u(0,x)$ for the initial condition.

Each of these three equations is integrable and possesses a \emph{Lax pair}. A distinctive feature of this group of equations is that the Lax operator $L_u$ acts on the \emph{Hardy space} of the unit disc. Moreover, the Lax operator $L_u$ ``interacts'' with the natural structure of shifts on the Hardy space through simple explicit \emph{commutation relations with the shift operator}. As a consequence of this special structure, \emph{explicit formulas} for the solutions of these equations have been discovered in the last several years \cite{G1,B,G2,Maehlen}. These explicit formulas are tied to the structure of the Hardy space and involve the Lax operator $L_{u_0}$ for the initial condition $u_0$.

Our focus will be the phenomenon of singularity formation, loosely understood as the breakdown of global existence/uniqueness or the loss of smoothness for solutions of our PDE. For our equations, the picture is as follows: 

\begin{table}[ht]
\caption{Singularity formation for (BO), (CS$\pm$) and (Bu).}
\label{tab:x1}
\begin{tabular}{|c|c|}
\hline
\textbf{Equation} & \textbf{Feature}
\\
\hline
(BO) & Global existence (no singularity formation)
\\
\hline
(CS$-$) & Global existence  (no singularity formation)
\\
\hline
(CS$+$), $\norm{u_0}_{L^2}\leq1$ & Global existence  (no singularity formation)
\\
\hline
(CS$+$), $\norm{u_0}_{L^2}>1$ & Singularity formation for \emph{some} $u_0$ at \emph{some} $t>0$
\\
\hline
(Bu) with non-constant $u_0$ & Singularity formation for \emph{all} $u_0$ 
\\
 & at \emph{all} sufficiently large $t>0$
\\
\hline
\end{tabular}
\end{table}

The purpose of this work is to understand how these differences between equations arise, looking through the prism of the spectral theory of the underlying Lax operators. We emphasise that we do not prove new results on the existence, uniqueness or singularity formation for these PDEs; all such facts are taken from the literature. What is new here is the operator-theoretic point of view, which explains these facts in a unified way through the properties of an isometry $\Sigma$ appearing in the explicit formula \eqref{eq:x11}, \eqref{eq:x12} below. 

\subsection{Some history and phenomenology}\label{sec:x2}
The Burgers equation \eqref{eq:x3} (named after J.~M.~Burgers \cite{Burgers}) is the simplest model of steepening and breaking of nonlinear waves; see e.g. \cite[Section~3.4]{Evans} or \cite{Whitham}. It describes the velocity field of a one-dimensional gas of non-interacting particles, each moving with constant velocity. Writing \eqref{eq:x3} as $\partial_t u+2u\,\partial_x u=0$, we see that $u$ is constant along the characteristics $x=y+2tu_0(y)$, which are the particle trajectories; thus, $2u(t,x)$ is the velocity of the particle at position $x$ at time $t$. Geometrically, the graph of $u(t,\cdot)$ is obtained from the graph of $u_0$ by moving each point $(y,u_0(y))$ horizontally to $(y+2tu_0(y),u_0(y))$, i.e. with speed equal to twice its height.

Suppose, for example, that $u_0$ is positive and has a single maximum. Then the whole profile moves to the right, and the points near the crest move faster than the points ahead of it. The front of the wave therefore steepens, and eventually the profile ``tips over'' and becomes multi-valued. This happens for $t>T_+$, where
\[
T_+=-\frac{1}{2\min_{\bbT} u_0'}
\]
is the first time at which the map $y\mapsto y+2tu_0(y)$ ceases to be a diffeomorphism. As $t\to T_+$, the solution $u$ stays bounded, but along the characteristic starting at a point $y$ where $u_0'$ is minimal, we have
\[
\partial_x u=\frac{u_0'(y)}{1+2tu_0'(y)}\to-\infty.
\]
Since every non-constant $u_0\in C^\infty(\bbT)$ has $\min u_0'<0$, a singularity always forms. In the notation used below, the blow-up time for \eqref{eq:x3} is $T_*=T_+$. 

The Benjamin--Ono equation \eqref{eq:x1} was introduced by Benjamin \cite{Benjamin}, Davis and Acrivos \cite{DA} and Ono \cite{Ono} as a model for long internal gravity waves in a two-layer fluid of infinite depth (see \cite{Paulsen} for a rigorous justification). It differs from \eqref{eq:x3} by the dispersive term $\partial_x\abs{D}u$, which counteracts the steepening caused by the nonlinear term $\partial_x(u^2)$ and prevents singularity formation. Global existence and uniqueness of smooth solutions go back to Saut \cite{Saut}. The equation \eqref{eq:x1} possesses travelling waves: solitary waves on $\bbR$ and periodic travelling waves on $\bbT$ \cite{Benjamin,AT}. For small dispersion, i.e. for \eqref{eq:x4} with $\eps\to0$, the solution does not break; instead, after the time $T_+$ it develops rapid oscillations of wavelength $O(\eps)$ (a ``dispersive shock wave'') and converges only weakly as $\eps\to0$. 

Of most interest to us is the Calogero--Sutherland equation \eqref{eq:x2}, for which singularity formation is much more subtle. The equation arose in physics in two ways. The defocusing equation is the infinite-depth limit of the intermediate NLS equation of Pelinovsky \cite{Pel95} (see also \cite{PG95}), which models wave packets at the interface of two fluids. The focusing equation was derived by Abanov, Bettelheim and Wiegmann \cite{ABW} as a formal continuum limit of the Calogero--Sutherland particle system \cite{Calogero,Sutherland}. The mathematical study began with G\'erard and Lenzmann \cite{GL} on $\bbR$ (where the equation is called the Calogero--Moser DNLS) and with Badreddine \cite{B} on $\bbT$. Badreddine proved global existence in the defocusing case, and in the focusing case for $\norm{u_0}<1$; the threshold $1$ is the $L^2$-norm of a travelling wave. 

Finite-time blow-up in the focusing case was first constructed on $\bbR$ by Kim, Kim and Kwon \cite{KKK} (see also \cite{HK,JK}), and on $\bbT$ by Chen and Lenzmann \cite{ChenL}, for a class of rational (``finite-gap'') initial data \cite{Bad25}. In contrast to \eqref{eq:x3}, the singularity here is not a steepening of a bounded profile but a \emph{concentration of mass} at a point of the circle. Roughly speaking (for the finite-gap data of \cite{ChenL}), in the simplest case of a single ``bubble'', as $t$ approaches the blow-up time $T_*$ the solution behaves like
\[
u(t,x)=\frac{\beta(t)}{1-\omega(t)\ee^{\ii x}}+u_*(x)+o(1),
\]
where $u_*$ is a smooth function, $\abs{\omega(t)}\to1$ and $\abs{\beta(t)}^2=(1-\abs{\omega(t)}^2)(1+o(1))$. As $\abs{\omega(t)}\to1$, the ``bubble'' concentrates near the point $\overline{\omega(T_*)}$ of the circle. For $t<T_*$, the $L^2$-norm of $u(t,\cdot)$ is conserved, while its $L^\infty$- and $H^s$-norms ($s>0$) blow up as $t\to T_*$. In the limit, mass is lost: $u(t)$ converges weakly to $u_*$, and one unit of mass disappears, $\norm{u_*}^2=\norm{u_0}^2-1$. In general, there may be several bubbles concentrating at distinct points, each carrying one unit of mass; see \cite{ChenL} for details.

\subsection{Preliminaries: the Hardy space of the unit disc}
In order to explain the key ideas of our approach, we recall some standard notation related to the Hardy space of the unit disc; see e.g. \cite{Nikolski} for details. Let $\bbT=\bbR/2\pi\bbZ$ be the unit circle, and let $L^2(\bbT)$ be the standard $L^2$-space with the inner product
\[
\jap{f,g}=\frac1{2\pi}\int_0^{2\pi}f(x)\overline{g(x)}\dd x
\]
and the corresponding norm denoted by $\norm{f}$. 
We write the Fourier coefficients of $f$ as
\begin{equation}
\widehat{f}(n)=\frac1{2\pi}\int_0^{2\pi} f(x)\ee^{-\ii nx}\dd x.
\label{eq:z2e}
\end{equation}
The Hardy space on the unit disc, which we denote\footnote{The standard notation in the Hardy space literature is  $H^2(\bbT)$, but it can be confused with the Sobolev space in this context.} 
 by $L^2_+(\bbT)$, can be defined as the subspace of $L^2(\bbT)$, 
\[
L^2_+(\bbT)=\{f\in L^2(\bbT): \widehat{f}(n)=0, \quad \forall n<0\}.
\]
We denote the corresponding orthogonal projection onto $L^2_+(\bbT)$ by $\Pi$:
\[
\Pi: L^2(\bbT)\to L^2_+(\bbT), \quad
\sum_{n=-\infty}^\infty \widehat{f}(n)\ee^{\ii nx}\mapsto \sum_{n=0}^\infty \widehat{f}(n)\ee^{\ii nx}.
\]
We shall often make use of the classical fact that elements $f$ of $L^2_+(\bbT)$ can be identified with holomorphic functions on the unit disc with the Taylor expansions
\begin{equation}
f(z)=\sum_{n=0}^\infty \widehat{f}(n)z^n, \quad \abs{z}<1.
\label{eq:z2d}
\end{equation} 

\subsection{The shift operator $S$ and the Toeplitz operator $T_\varphi$}
We use the standard notation $S$ for the shift operator in $L^2_+(\bbT)$ and $S^*$ for its adjoint:
\[
Sf(z)=zf(z), \quad S^*f(z)=\frac{f(z)-f(0)}{z}, \quad \abs{z}<1.
\]
Denoting by $\jap{\cdot,\1}\1$ the operator of projection onto constants and by $I$ the identity operator, we recall that $S$ satisfies the relations 
\begin{equation}
S^*S=I, \quad SS^*=I-\jap{\cdot,\1}\1.
\label{eq:z5}
\end{equation}
The sequence of elements
\begin{equation}
z^n=S^n\1, \quad n\geq0
\label{eq:z5a}
\end{equation}
is the canonical orthonormal basis in $L^2_+(\bbT)$. The Fourier coefficients \eqref{eq:z2e} of any $f\in L^2_+(\bbT)$ can be expressed as
\[
\widehat{f}(n)=\jap{f,z^n}=\jap{f,S^n\1}=\jap{(S^*)^nf,\1},\quad n\geq0.
\]
For future reference we note that the Taylor expansion \eqref{eq:z2d} of $f$ can be written as
\begin{equation}
f(z)
=\sum_{n=0}^\infty \widehat{f}(n)z^n
=\sum_{n=0}^\infty \jap{(S^*)^nf,\1}z^n
=\jap{(I-zS^*)^{-1}f,\1}, \quad \abs{z}<1.
\label{eq:z6}
\end{equation}
For a \emph{symbol} $\varphi\in L^\infty(\bbT)$, we denote by $T_\varphi$ the Toeplitz operator in $L^2_+(\bbT)$, 
\[
T_\varphi f=\Pi (\varphi\cdot f), \quad f\in L^2_+(\bbT).
\]
The assumption $\varphi\in L^\infty(\bbT)$ implies that $T_\varphi$ is bounded. 
We have $T_\varphi^*=T_{\overline{\varphi}}$ and in particular $T_\varphi$ is self-adjoint if $\varphi$ is real. For example, the operator $S$ (resp. $S^*$) is the Toeplitz operator with the symbol $\varphi(z)=z$ (resp. $\varphi(z)=\overline{z}$).

\subsection{The Lax operators and explicit formula}\label{sec:x4}
We return to our PDEs (BO), (CS) and (Bu) and reduce considerations to the Hardy space. In order to unify our notation in the three cases, we set 
\begin{align*}
\text{ (BO) and (Bu): }\quad v:=\Pi u, \qquad
\text{ (CS): }\quad v:=u.
\end{align*}
For (BO) and (Bu), the solution $u$ is real-valued and is therefore determined by its
positive-frequency part:
\begin{equation}
u=v+\overline{v}-\jap{v,\1}, \quad v:=\Pi u.
\label{eq:z7}
\end{equation}
For (CS), we restrict to
\emph{chiral} initial data $u_0\in L^2_+(\bbT)$, a class preserved by the flow, and so in fact $v=u=\Pi u$ in this case. We will also denote $v_0(x)=v(0,x)$ for the initial value of $v$. The smoothness of solutions is not the focus of our work, and so, in order to simplify our discussion, we shall assume throughout the paper that $u_0\in C^\infty(\bbT)$, and therefore $v_0\in C^\infty(\bbT)$.

All three equations (BO), (CS) and (Bu) possess a Lax pair structure. It was discovered by Nakamura \cite{Nakamura} and Bock and Kruskal \cite{BK} for (BO) (see also \cite{FA}), and by G\'erard and Lenzmann \cite{GL} for (CS) (see \cite{B} for the circle case; for (CS$-$) see also \cite{PG95}). For (Bu), the Lax pair is obtained from that of (BO) by letting the dispersion parameter $\eps$ in \eqref{eq:x4} tend to zero (see e.g. \cite{Maehlen}).

For all three equations, the Lax operators $L_u$, $u=u(t,\cdot)$, act on the Hardy space $L^2_+(\bbT)$ and are given by
\begin{equation}
\text{(BO)}\ \ L_u=D-T_u,
\qquad
\text{(CS$\pm$)}\ \ L_u=D\mp T_uT_u^*,
\qquad
\text{(Bu)}\ \ L_u=-T_u.
\label{eq:x16}
\end{equation}
Here $D$ is the restriction of $-\ii\partial_x$ to $L^2_+(\bbT)$; on the canonical basis \eqref{eq:z5a} it acts by $Dz^n=nz^n$, $n\geq0$. Clearly, $D$ is self-adjoint and 
\emph{positive semi-definite}. Since the Toeplitz operator $T_u$ is bounded, it follows that in each case $L_u$ is self-adjoint and lower semi-bounded; in the (Bu) case, $L_u$ is bounded. 

The Lax pair structure means that each of the equations can be equivalently written as
\[
\frac{\dd L_u}{\dd t}=[B_u,L_u],\quad u=u(t,\cdot),
\]
with a suitable skew-adjoint operator $B_u$. The operator $B_u$ can be written down explicitly; since its precise form plays no role in what follows, we omit it.

In order to write the explicit formula for the solutions of the three equations in a unified way, it will be convenient to introduce the ``renormalised Lax operators''
\begin{equation}
\text{(BO)}\ \ \calL_u=2L_u+I,
\qquad
\text{(CS$\pm$)}\ \ \calL_u=-2L_u-I,
\qquad
\text{(Bu)}\ \ \calL_u=2L_u.
\label{eq:x16a}
\end{equation}
With this notation, in all three cases, the solution of the PDE on its maximal interval of existence in forward time, $[0,T_*)$, can be expressed by the explicit formula
\[
v(t)=\calU(t)v_0,
\]
where $\calU(t)$ is the \emph{linear} operator in $L^2_+(\bbT)$, defined by 
\begin{equation}
(\calU(t)f)(z)=\jap{(I-z\ee^{\ii t\calL_{u_0}}S^*)^{-1}f,\1},
\quad\abs{z}<1.
\label{eq:x8}
\end{equation}
The nonlinearity enters only through the dependence of $L_{u_0}$ on $u_0$. Note also that for $t=0$ formula \eqref{eq:x8} becomes \eqref{eq:z6}, i.e. $\calU(0)=I$. 

The explicit formula \eqref{eq:x8} was found by G\'erard \cite{G1} for (BO), following the earlier formula of G\'erard and Grellier \cite{GG1} for the cubic Szeg\H{o} equation, and by Badreddine \cite{B} for (CS). For (Bu), M{\ae}hlen \cite{Maehlen} obtained it from the formula for (BO) in the zero-dispersion limit; see also \cite{Gassot} and \cite{G2}.
For background on this family of equations and their explicit formulas, see
\cite{GEMS,GICM}.

\subsection{Loss of $L^2$-norm}\label{sec:x3}
Let us address the following question: 

\bigskip
\centerline{\emph{What is the meaning of $\calU(t)v_0$ beyond the singularity formation time $T_*$?}}
\bigskip

In Section~\ref{sec:zz} we show that for \emph{any} self-adjoint operator $\calL_{u_0}$ and \emph{any} $t\in\bbR$, the definition \eqref{eq:x8} makes sense and produces a bounded operator $\calU(t)$ on $L^2_+(\bbT)$. 
%Thus, the element $\calU(t)v_0$ of the Hardy space is well-defined for all $t$. 
Furthermore, $\calU(t)$ is a partial isometry:
\begin{equation}
\norm{\calU(t)f}=\norm{P_{(\Ker\calU)^\perp}f},
\label{eq:x10}
\end{equation}
where $P_{(\Ker\calU)^\perp}$ is the orthogonal projection onto the orthogonal complement to the kernel $\Ker\calU(t)$. This kernel may or may not be trivial, and this issue will play a key role in what follows. If $\Ker\calU(t)=\{0\}$, then $\calU(t)$ is unitary. 

In particular, $\calU(t)v_0$ is well defined for all $t$ and all $v_0$, regardless of whether a singularity forms, and
\begin{equation}
\norm{\calU(t)v_0}\leq\norm{v_0}.
\label{eq:x9}
\end{equation}
Thus, $v_0\mapsto \calU(t)v_0$ provides an extension of the flow map. Of course, beyond the singularity formation time $T_*$ the link between $\calU(t)v_0$ and the original PDE may be lost. In any case, the operator $\calU(t)$ appears to be a more ``robust'' mathematical object than the PDE itself. 

On the other hand, the $L^2$-norm (the ``mass'') of the solution $\norm{u(t,\cdot)}^2$ is an integral of motion for all three equations. For (CS) we have $u=v$, while for (BO) and (Bu) $u$ is real-valued and therefore 
\[
\norm{u}^2=2\norm{v}^2-\abs{\jap{u,\1}}^2, \quad v=\Pi u.
\]
Since the mean $\jap{u,\1}$ is also an integral of motion, the conservation of the $L^2$-norm of $u$ is equivalent to that of $v$; thus equality holds in \eqref{eq:x9} on the maximal interval of existence $[0,T_*)$. 

Remarkably, the converse is also true, and in fact two separate phenomena are at play here.

(a) \emph{Singularity formation and loss of mass.} The singularity formation time $T_*$ is exactly the time when $\calU(t)v_0$ begins to lose mass:
\[
T_*=\sup\{T:\ \norm{\calU(t)v_0}=\norm{v_0}\ \ \forall t\in[0,T]\}.
\]
For (BO), (CS$-$) and (CS$+$) with $\norm{u_0}<1$ this is trivial: there is no singularity and no loss of mass. For general (CS$+$) data, it is due to Chen and Lenzmann \cite{ChenL} (see Proposition~\ref{prp:c0}(iii)). For (Bu) we prove it in Section~\ref{sec:e}, where our notation is $T_*=T_+$.

(b) \emph{Loss of mass and the kernel of $\calU(t)$.} This is a statement for each fixed $t$. By \eqref{eq:x10}, $\calU(t)v_0$ loses mass if and only if $v_0\not\perp\Ker\calU(t)$. A priori, $\Ker\calU(t)$ could be non-trivial but orthogonal to $v_0$; then $\calU(t)$ would fail to be unitary without this being visible on $v_0$. It turns out that this never happens: the initial condition $v_0$ always ``sees'' the kernel. Thus, for every $t$,
\[
\norm{\calU(t)v_0}<\norm{v_0}
\quad\Longleftrightarrow\quad
\Ker\calU(t)\neq\{0\}
\quad\Longleftrightarrow\quad
\text{$\calU(t)$ is not unitary.}
\]

Combining (a) and (b), we arrive at the following heuristic summary:
\[
\text{singularity formation}
\quad\overset{\text{(a)}}{\Longleftrightarrow}\quad
\text{loss of mass}
\quad\overset{\text{(b)}}{\Longleftrightarrow}\quad
\text{failure of unitarity of } \calU(t).
\]

\subsection{Unitarity of $\calU(t)$ and the Wold decomposition of $S\ee^{-\ii t\calL_{u_0}}$}
\label{sec:x7}
The key component of the definition \eqref{eq:x8} of $\calU(t)$ is the isometry 
\begin{equation}
\Sigma(t)=S\ee^{-\ii t\calL_{u_0}},
\label{eq:x11}
\end{equation}
i.e. we can write \eqref{eq:x8} as 
\begin{equation}
(\calU(t)f)(z)=\Jap{\bigl(I-z(\Sigma(t))^*\bigr)^{-1}f,\1}, 
\quad\abs{z}<1. 
\label{eq:x12}
\end{equation}
From now on, we will write $\calU$ in place of $\calU(t)$ and $\Sigma$ in place of $\Sigma(t)$ if no confusion can arise. In Section~\ref{sec:z} we recall the Wold decomposition of \emph{any} isometry $\Sigma$
\begin{equation}
\Sigma
=
\begin{pmatrix}
\Sigma_{\rm cnu}&0
\\
0&\Sigma_{\rm unit}
\end{pmatrix}
\quad\text{ in }\quad
L^2_+(\bbT)=\calH_{\rm cnu}\oplus\calH_{\rm unit}
\label{eq:wd}
\end{equation}
into the orthogonal sum of the completely non-unitary (cnu) part $\Sigma_{\rm cnu}$ and the unitary part $\Sigma_{\rm unit}$. In Section~\ref{sec:zz} we will see that 
\[
\Ker \calU=\calH_{\rm unit},
\]
and therefore the following are equivalent: 
\begin{itemize}
\item
$\Ker\calU=\{0\}$;
\item
the unitary part $\Sigma_{\rm unit}$ is trivial, i.e. $\Sigma$ is completely non-unitary. 
\end{itemize}
This demonstrates that singularity formation in our PDE is linked to a question of spectral theory: whether $\Sigma$ has a non-zero unitary part $\Sigma_{\rm unit}$. 

Our main tool is a new abstract result, which we call the \emph{dimension estimate} (Theorem~\ref{thm:a1}): it bounds the dimension of the unitary subspace of an isometry $\Sigma$ in terms of the commutator of $\Sigma$ with a lower semi-bounded self-adjoint operator $L$. Applying it with $L$ being the Lax operator and combining it with the equivalence above, we give short direct proofs of the unitarity of $\calU$ in the (BO), (CS$-$) and small-mass (CS$+$) cases.

Furthermore, the \emph{nature} of the unitary part $\Sigma_{\rm unit}$ can be linked to the manner in which singularity formation occurs. Indeed, we show the following. 

In the (CS$+$) case, the dimension of $\Ker \calU=\calH_{\rm unit}$ is always finite. This implies that the loss of mass for (CS$+$) is ``quantised'', i.e. always happens in integer units:
\begin{equation}
\norm{\calU v_0}^2=\norm{v_0}^2-\dim\Ker\calU.
\label{eq:x13}
\end{equation}

By contrast, in the Burgers case (Bu), the unitary part $\Sigma_{\rm unit}$ is always purely absolutely continuous, and the kernel of $\calU$ is either trivial or infinite-dimensional. This is consistent with the fact that the loss of mass in the Burgers case is continuous in time; see \cite[Theorem~1.2]{Maehlen}.

\subsection{Commutation relations}
The interaction of Lax operators \eqref{eq:x16} with the shift $S$ is governed by two elementary identities
\begin{equation}
S^*DS=D+I,
\qquad
S^*T_\varphi S=T_\varphi,
\quad \varphi\in L^\infty(\bbT).
\label{eq:x13aa}
\end{equation}
The first identity follows from the Leibniz rule $D(zf)=zf+zDf$, and the second one is the Brown--Halmos formula \cite{BH}; it is easy to check directly by evaluating the sesquilinear forms of operators on both sides on elements of the canonical basis. 

From \eqref{eq:x13aa}, by a short calculation (see Section~\ref{sec:z4}), one derives the identities for $\Sigma=S\ee^{-\ii t\calL_{u_0}}$
\begin{align}
\text{(BO)}\quad
\Sigma^* L_{u_0}\Sigma&=L_{u_0}+I,
\label{eq:x15aa}
\\
\text{(CS$\pm$)}\quad
\Sigma^*L_{u_0}\Sigma&=L_{u_0}+I\mp\jap{\cdot,\Sigma^*v_0}\Sigma^* v_0,
\label{eq:x15bb}
\\
\text{(Bu)}\quad
\Sigma^*L_{u_0}\Sigma&=L_{u_0}.
\label{eq:x15cc}
\end{align}
These relations are the engine of our proofs. As we shall see, the differences in the structure of $\Sigma^*L_{u_0}\Sigma-L_{u_0}$ ultimately explain the different patterns of singularity formation. 

\subsection{Key ideas of proofs}\label{sec:x5}
In order to explain how the relations \eqref{eq:x15aa}--\eqref{eq:x15cc}  are used, we put them in an abstract form. Let $L$ be a lower semi-bounded self-adjoint operator and let $\Sigma$ be an isometry. Ignoring for the moment all questions related to domains, let us denote 
\begin{equation}
\Delta=\Sigma^*L\Sigma-L.
\label{eq:x18}
\end{equation}
Let us first assume that $\Delta\geq aI$ with some $a>0$. Let $P_{\rm unit}$ be the orthogonal projection onto $\calH_{\rm unit}$ in the Wold decomposition \eqref{eq:wd}, and let 
\[
L_{\rm unit}=P_{\rm unit}L|_{\calH_{\rm unit}}
\]
be the compression of $L$ onto $\calH_{\rm unit}$. 
Compressing \eqref{eq:x18} onto $\calH_{\rm unit}$ and using $\Delta\geq aI$, we find
\[
\Sigma_{\rm unit}^*L_{\rm unit}\Sigma_{\rm unit}\geq L_{\rm unit}+aI. 
\]
Let $m$ be the bottom of the spectrum of $L_{\rm unit}$; it is finite because $L$ is lower semi-bounded. Since $\Sigma_{\rm unit}$ is unitary, the bottom of the spectrum of the left-hand side is also $m$, and so $m\geq m+a$, which is impossible unless $\calH_{\rm unit}=\{0\}$. 

More generally, let $\Delta\geq aI-K$, where $K\geq0$ is trace class. Assume, again heuristically, that $\calH_{\rm unit}$ is finite-dimensional and contained in $\Dom L$. Taking the trace of the compression of \eqref{eq:x18} onto $\calH_{\rm unit}$, we see that the terms involving $L$ cancel out by the unitarity of $\Sigma_{\rm unit}$, and so 
\begin{equation}
\Tr(P_{\rm unit}\Delta P_{\rm unit})=0.
\label{eq:x19}
\end{equation}
Combining this with $\Delta\geq aI-K$, we find $0\geq a\dim\calH_{\rm unit}-\Tr K$, i.e. 
\[
\dim\calH_{\rm unit}\leq\frac1a\Tr K. 
\]
This is the content of Theorem~\ref{thm:a1}, which is the central abstract result of the paper; we call it the \emph{dimension estimate}. The identity \eqref{eq:x19} also has a version for a single eigenvector (Theorem~\ref{thm:a3}): if $\Sigma f=\lambda f$ with $\abs{\lambda}=1$, then $\jap{\Delta f,f}=0$. 

Now let us come back to the commutation relations \eqref{eq:x15aa}--\eqref{eq:x15cc} and discuss the consequences of the dimension estimate.

\begin{itemize}
\item
For (BO) and (CS$-$) we have $\Delta\geq I$, and so the dimension estimate with $a=1$ and $K=0$ gives $\Ker\calU=\calH_{\rm unit}=\{0\}$. Thus, $\calU$ is unitary.
\item
For (CS$+$), the dimension estimate applies with $a=1$ and $K=\jap{\cdot,\Sigma^*u_0}\Sigma^*u_0$. Since $\Tr K=\norm{\Sigma^*u_0}^2=\norm{S^*u_0}^2$, we obtain
\[
\dim\Ker\calU\leq\norm{S^*u_0}^2\leq \norm{u_0}^2.
\]
In fact, with a little more work we prove that the first inequality is strict whenever $S^*u_0\neq0$ (Theorem~\ref{thm:c3}), and so $\calU$ is unitary if $\norm{S^*u_0}\leq1$, and in particular if $\norm{u_0}\leq1$. The strict inequality does not follow from the dimension estimate alone; it uses the specific structure of (CS$+$), namely the virial-type identity discussed below.

\item
Further, for (CS$+$), let $f$ be a normalised eigenvector of $\Sigma_{\rm unit}$. Since 
\[
\Delta=I-\jap{\cdot,\Sigma^*u_0}\Sigma^*u_0,
\]
the relation $\jap{\Delta f,f}=0$ gives $\abs{\jap{u_0,f}}=1$; this is the ``virial-type identity'' of Chen and Lenzmann \cite{ChenL}. Since $\calH_{\rm unit}$ is finite-dimensional, it has an orthonormal basis of eigenvectors $f_1,\dots,f_N$ of $\Sigma_{\rm unit}$. Then we find
\[
\norm{P_{\rm unit}u_0}^2=\sum_{n=1}^N \abs{\jap{u_0,f_n}}^2=N=\dim\calH_{\rm unit}.
\]
This leads to \eqref{eq:x13}.
\item
For (Bu) we have $\Delta=0$, and the dimension estimate gives no information; in fact, $\calH_{\rm unit}$ may be infinite-dimensional. Here both the results and the argument are of a different nature; however, they are ultimately based on the commutation relation \eqref{eq:x15cc}. We first show that the unitary part $\Sigma_{\rm unit}$ has no point spectrum. This shows that $\Ker\calU$ is either trivial or infinite-dimensional. A more refined argument, based on the F.~and M.~Riesz theorem, also excludes singular continuous spectrum of $\Sigma_{\rm unit}$. 
\end{itemize}

\subsection{The structure of the paper}
The paper is organised as follows. Section~\ref{sec:z} sets out the general framework of isometries in a Hilbert space and states the dimension estimate (its proof is in Appendix~\ref{sec:a3}). Section~\ref{sec:zz} discusses the construction of the operator $\calU$ of \eqref{eq:x12} in an abstract form and states the stability principle for $\calU$. 
Sections~\ref{sec:d}, \ref{sec:c} and \ref{sec:e} treat (BO), (CS)
and (Bu) in turn. In Section~\ref{sec:f} we briefly discuss two further
equations whose Lax operators act on the Hardy space, the cubic Szeg\H{o}
equation and the half-wave maps equation.

\subsection{Statement on the use of AI}
Anthropic's Claude was extensively used during the exploratory and preparatory stages
of this work. It assisted in working out technical details, including auxiliary lemmas, as well as with literature retrieval, consistency checks, and \LaTeX\ preparation. The authors take full responsibility for the mathematical
content of the paper.

\subsection{Acknowledgements}
PG was partially supported by the French Agence Nationale de la Recherche grant \url{https://doi.org/10.67599/ANR-24-CE40-3260}.

%%%%%%%%%%%%%%%%%%%%%%%%%%%%%%%%%%%%%%
%%%%%%%%%%%%%%%%%%%%%%%%%%%%%%%%%%%%%%
\section{The Wold decomposition and the dimension estimate}\label{sec:z}
%%%%%%%%%%%%%%%%%%%%%%%%%%%%%%%%%%%%%%
%%%%%%%%%%%%%%%%%%%%%%%%%%%%%%%%%%%%%%

\subsection{The Wold decomposition of an isometry $\Sigma$}
Let $\Sigma$ be an isometry in a Hilbert space $\calH$, i.e. $\Sigma^*\Sigma=I$.  Below we recall the \emph{Wold decomposition} of $\calH$ into the completely non-unitary (cnu) and unitary (unit) subspaces of $\Sigma$. For the details, see e.g. \cite[Section~I.1]{SzNF}. 
%%%%%%%%%%%%%%%%%%%%%%%%%%
\begin{proposition}[The Wold decomposition]
\label{prp:z0}
%%%%%%%%%%%%%%%%%%%%%%%%%%
Let $\Sigma$ be an isometry in a Hilbert space $\calH$. Define the subspaces
\begin{align}
\calH_{\rm cnu}
=&\{f\in \calH: \lim_{m\to\infty}\norm{(\Sigma^*)^m f}=0\},
\label{eq:z2}
\\
\calH_{\rm unit}=&
\{f\in \calH: \norm{(\Sigma^*)^mf}=\norm{f},\ \forall m\geq0\}.
\label{eq:z2a}
\end{align}
Then $\calH=\calH_{\rm cnu}\oplus\calH_{\rm unit}$ and both subspaces $\calH_{\rm cnu}$ and $\calH_{\rm unit}$ are invariant for $\Sigma$, i.e. we have the decomposition 
\begin{equation}
\Sigma
=
\begin{pmatrix}
\Sigma_{\rm cnu}&0
\\
0&\Sigma_{\rm unit}
\end{pmatrix}
\quad\text{ in }\quad
\calH=\calH_{\rm cnu}\oplus\calH_{\rm unit}.
\label{eq:z2b}
\end{equation}
Furthermore, 
\begin{enumerate}[\rm (i)]
\item
$\Sigma_{\rm cnu}$ is completely non-unitary, i.e. $\calH_{\rm cnu}$ has no non-zero subspaces invariant for $\Sigma$ on which $\Sigma$ is unitary.
\item
$\Sigma_{\rm unit}$ is unitary, and $\calH_{\rm unit}$ is the maximal unitary subspace for $\Sigma$, i.e. it is the maximal invariant subspace such that the restriction $\Sigma|_{\calH_{\rm unit}}$ is unitary.
\end{enumerate}
\end{proposition}
We will use the notation $P_{\rm cnu}$ (resp. $P_{\rm unit}$) for the orthogonal projection onto $\calH_{\rm cnu}$ (resp. onto $\calH_{\rm unit}$). 

Observe that for the shift operator $S$ on the Hardy space, we have $\norm{(S^*)^nf}\to0$ for any $f$. By \eqref{eq:z2}, it follows that $S$ is completely non-unitary, i.e. $\calH_{\rm unit}=\{0\}$ in this case. 

\subsection{The dimension estimate}\label{sec:a2}
Let $L$ be a self-adjoint lower semi-bounded operator in a Hilbert space $\calH$:
\[
L\geq cI, \quad c\in\bbR
\]
($L$ is the abstract version of a Lax operator) and $\Sigma$ be an isometry in $\calH$ that maps $\Dom L$ into itself. We will assume that the commutator $L\Sigma-\Sigma L$, defined initially on $\Dom L$, extends to a bounded operator on the whole space $\calH$. As in Section~\ref{sec:x5}, we consider the operator
\begin{equation}
\Delta:=\Sigma^*L\Sigma-L=\Sigma^*(L\Sigma-\Sigma L),
\label{eq:a1}
\end{equation}
which is bounded by the above assumption. Clearly, $\Delta$ is self-adjoint. 
%%%%%%%%%%%%%%%%%%%%
\begin{theorem}[Dimension estimate]
%%%%%%%%%%%%%%%%%%%%
\label{thm:a1}
Assume the following:
\begin{enumerate}[\rm (1)]
\item
$L$ is a lower semi-bounded self-adjoint operator in a Hilbert space $\calH$;
\item
$\Sigma$ is an isometry on $\calH$ such that $\Sigma(\Dom L)\subset\Dom L$ and the commutator $L\Sigma-\Sigma L$, defined initially on $\Dom L$, extends to a bounded operator on $\calH$;
\item
the bounded self-adjoint operator $\Delta=\Sigma^*L\Sigma-L$ satisfies 
\begin{equation}
\Delta\geq aI-K,
\label{eq:a12}
\end{equation}
where $a>0$ is a real number and $K\geq0$ is a trace-class operator. 
\end{enumerate}
Then the unitary subspace in the Wold decomposition of $\Sigma$ satisfies
\begin{equation}
\dim\calH_{\rm unit}\leq \frac1a\Tr K.
\label{eq:a11}
\end{equation}
In particular, if $K=0$, then $\calH_{\rm unit}=\{0\}$. 
\end{theorem}
In order to preserve the flow of this non-technical exposition, we defer the proof to the Appendix. 

The (Bu) case shows that one cannot take $a=0$ in Theorem~\ref{thm:a1}; indeed, in the (Bu) case $\Delta=0$ by \eqref{eq:x15cc}, while the subspace $\calH_{\rm unit}$ may be infinite-dimensional.

\subsection{Abstract virial-type identity}
We will need another general theorem which looks almost evident and is the basis of the virial-type identity for (CS$+$) in Section~\ref{sec:c}.
%%%%%%%%%%%%%%%%%%%%
\begin{theorem}\label{thm:a3}
%%%%%%%%%%%%%%%%%%%%
Assume hypotheses {\rm (1)} and {\rm (2)} of Theorem~\ref{thm:a1}. 
Let $\Sigma f=\lambda f$ with $\abs{\lambda}=1$. Then 
\[
\jap{\Delta f,f}=0.
\]
\end{theorem}
Of course, formally this follows by using the eigenvalue equation for $f$:
\[
\jap{\Sigma^*L\Sigma f,f}=\jap{L\Sigma f,\Sigma f}=\abs{\lambda}^2\jap{Lf,f}=\jap{Lf,f}.
\]
However, we do not know whether $f$ belongs to the domain of $L$, and therefore this calculation is not legitimate. 
\begin{proof}[Proof of Theorem~\ref{thm:a3}]
Denote 
\begin{equation}
V:=L\Sigma-\Sigma L;
\label{eq:a1a}
\end{equation}
by our assumption, $V$ extends to a bounded operator on $\calH$. Since $\Sigma$ is an isometry and $\abs{\lambda}=1$, we have $\Sigma^*f=\overline{\lambda}f$. 
Since $\Delta=\Sigma^*V$, it follows that
\[
\jap{\Delta f,f}=\jap{Vf,\Sigma f}=\overline{\lambda}\jap{Vf,f},
\]
and so it suffices to prove that $\jap{Vf,f}=0$. 
Let $s>0$ be a sufficiently large real number. Adding $s\Sigma$ to both sides of the definition of $V$, we find
\[
(L+s)\Sigma=\Sigma(L+s)+V.
\]
Multiplying both sides by the resolvent $R_s:=(L+s)^{-1}$, we obtain a commutation identity with \emph{bounded} operators
\[
\Sigma R_s=R_s\Sigma+R_sVR_s.
\]
Now take the quadratic form of both sides on $f$ and observe that the terms containing $\Sigma$ cancel out: 
\[
\jap{R_s\Sigma f,f}=\lambda\jap{R_sf,f}=\jap{R_sf,\Sigma^*f}=\jap{\Sigma R_sf,f}
\]
(this calculation is legitimate as all operators are bounded).
We are left with 
\[
\jap{VR_sf,R_sf}=0.
\]
Now let us multiply this by $s^2$ and let $s\to\infty$. Noticing that $\norm{sR_sf-f}\to0$, we obtain $\jap{Vf,f}=0$. 
\end{proof}
Roughly speaking, our proof of Theorem~\ref{thm:a1} in the Appendix follows the same idea: we translate the assumption \eqref{eq:a12} into the language of resolvents and then follow the heuristic outline of Section~\ref{sec:x5} in this language.

\subsection{Commutation relations}\label{sec:z4}
Here we explain the derivation of the commutation relations \eqref{eq:x15aa}--\eqref{eq:x15cc}. 
We start from the two elementary identities
\begin{equation}
DS=S(D+I),
\qquad
T_\varphi S=ST_\varphi+\jap{\cdot,S^*\Pi\overline{\varphi}}\1,
\quad \varphi\in L^\infty(\bbT).
\label{eq:x13a}
\end{equation}
The first identity is the Leibniz rule $D(zf)=zf+zDf$. For the second identity, multiplying the Brown--Halmos formula $S^*T_\varphi S=T_\varphi$ by $S$ on the left and using that $SS^*=I-\jap{\cdot,\1}\1$, we find
\[
T_\varphi S
=ST_\varphi+\jap{T_\varphi S\,\cdot,\1}\1
=ST_\varphi+\jap{\cdot,S^*T_{\overline{\varphi}}\1}\1,
\]
which gives the second relation in \eqref{eq:x13a} by noticing that $T_{\overline{\varphi}}\1=\Pi\overline{\varphi}$.

Recalling our definitions \eqref{eq:x16} of the Lax operators $L_u$, from \eqref{eq:x13a} we obtain the commutation relations (recall that $v=\Pi u$ for (BO) and (Bu) and $v=u$ for (CS))
\begin{align}
\text{(BO)}\quad
L_uS&=S(L_u+I)-\jap{\cdot,S^*v}\1,
\label{eq:x17a}
\\
\text{(CS$\pm$)}\quad
L_uS&=S(L_u+I)\mp\jap{\cdot,S^*v}v,
\label{eq:x17b}
\\
\text{(Bu)}\quad
L_uS&=SL_u-\jap{\cdot,S^*v}\1,
\label{eq:x17c}
\end{align}
which hold on $\Dom L_u$. 
For (BO) and (Bu), relations \eqref{eq:x17a} and \eqref{eq:x17c} are immediate consequences of \eqref{eq:x13a}. 
Let us briefly explain the derivation of the commutation relation \eqref{eq:x17b}. 
The key point is the commutation of $T_uT_{u}^*$ with $S$. 
We have $T_{u}^*=T_{\overline{u}}$. 
For $u\in L^2_+(\bbT)$ we have $\Pi u=u$, and $\Pi\overline{u}$ is a constant, so that $S^*\Pi\overline{u}=0$. Thus, the second relation in \eqref{eq:x13a} gives 
\[
T_{\overline u}S=ST_{\overline u}+\jap{\cdot,S^*u}\1,
\qquad
T_uS=ST_u.
\]
Using these relations and $T_u\1=u$, we find
\[
T_uT_{\overline u}S
=
T_u\bigl(ST_{\overline u}+\jap{\cdot,S^*u}\1\bigr)
=
ST_uT_{\overline u}+\jap{\cdot,S^*u}u.
\]
From here, using the definition $L_u=D\mp T_uT_u^*$ and the first relation in \eqref{eq:x13a}, we immediately get \eqref{eq:x17b}. 

Now let $u=u_0$ and recall that $\Sigma=S\ee^{-\ii t\calL_{u_0}}$. By the definition  \eqref{eq:x16a} of $\calL_{u_0}$, the unitary operator $\ee^{-\ii t\calL_{u_0}}$ commutes with $L_{u_0}$. Multiplying \eqref{eq:x17a}--\eqref{eq:x17c} on the right by $\ee^{-\ii t\calL_{u_0}}$, we obtain commutation relations of the same structure for
the isometry $\Sigma$: 
\begin{align}
\text{(BO)}\quad
L_{u_0}\Sigma&=\Sigma(L_{u_0}+I)-\jap{\cdot,\Sigma^*v_0}\1,
\label{eq:x15a}
\\
\text{(CS$\pm$)}\quad
L_{u_0}\Sigma&=\Sigma(L_{u_0}+I)\mp\jap{\cdot,\Sigma^*v_0}v_0,
\label{eq:x15b}
\\
\text{(Bu)}\quad
L_{u_0}\Sigma&=\Sigma L_{u_0}-\jap{\cdot,\Sigma^*v_0}\1.
\label{eq:x15c}
\end{align}
Finally, multiplying by $\Sigma^*$ on the left, using $\Sigma^*\Sigma=I$ and $\Sigma^*\1=0$, we obtain the relations \eqref{eq:x15aa}--\eqref{eq:x15cc}. 
Relations \eqref{eq:x15a}--\eqref{eq:x15c} show that in all three cases the commutator $L_{u_0}\Sigma-\Sigma L_{u_0}$ is bounded.

%%%%%%%%%%%%%%%%%%%%%%%%%%%%%%%%%%%%%%
%%%%%%%%%%%%%%%%%%%%%%%%%%%%%%%%%%%%%%
\section{The operator $\calU$ and the stability principle}\label{sec:zz}
%%%%%%%%%%%%%%%%%%%%%%%%%%%%%%%%%%%%%%
%%%%%%%%%%%%%%%%%%%%%%%%%%%%%%%%%%%%%%

\subsection{The set-up}
In this section, $\Sigma$ is an ``abstract'' isometry on $\calH=L^2_+(\bbT)$ such that the kernel of $\Sigma^*$ is one-dimensional and spanned by $\1$:
\[
\Ker\Sigma^*=\Span\{\1\}.
\]
This mirrors the case \eqref{eq:x11}. In other words, we assume that $\Sigma$ satisfies 
\begin{equation}
\Sigma^*\Sigma=I, \quad \Sigma\Sigma^*=I-\jap{\cdot,\1}\1
\label{eq:z1a}
\end{equation}
(compare with \eqref{eq:z5}). In this case the subspace $\calH_{\rm cnu}$ in the Wold decomposition of $\Sigma$ admits a description in concrete terms as follows. 
Consider the sequence of vectors 
\begin{equation}
\Sigma^m \1, \quad m\geq0.
\label{eq:z1b}
\end{equation}
Since $\Sigma$ is an isometry, these vectors have norm one. Further, for $m>k$, we have 
\[
\jap{\Sigma^m \1,\Sigma^k \1}=\jap{\Sigma^{m-k-1}\1,\Sigma^*\1}=0
\quad\text{ since $\Sigma^*\1=0$,}
\]
and so the sequence \eqref{eq:z1b} is orthonormal (compare with \eqref{eq:z5a}). This sequence may or may not be complete in $L^2_+(\bbT)$, and the question of its completeness will play a fundamental role in what follows. 
From \eqref{eq:z1a} we find 
\[
\norm{\Sigma^*f}^2=\norm{f}^2-\abs{\jap{f,\1}}^2.
\]
Iterating, this gives
\[
\norm{(\Sigma^*)^m f}^2
=
\norm{f}^2-\sum_{k=0}^{m-1}\abs{\jap{f,\Sigma^k \1}}^2.
\]
Taking $m\to\infty$, we obtain
\[
\lim_{m\to\infty}\norm{(\Sigma^*)^m f}^2
=
\norm{f}^2-\sum_{k=0}^{\infty}\abs{\jap{f,\Sigma^k \1}}^2
\]
where the limit exists by monotonicity. 
Comparing with \eqref{eq:z2}, we see that 
\begin{equation}
\calH_{\rm cnu}=\clos\Span\{\Sigma^m \1\}_{m=0}^\infty.
\label{eq:z8}
\end{equation}

\subsection{The operator $\calU$}
With $\Sigma$ as above (see \eqref{eq:z1a}), we introduce the operator $\calU$ in $L^2_+(\bbT)$ by 
\begin{equation}
(\calU f)(z)=\jap{(I-z\Sigma^*)^{-1}f,\1}
=\sum_{m=0}^\infty z^m \jap{(\Sigma^*)^mf,\1}
=\sum_{m=0}^\infty z^m \jap{f,\Sigma^m\1}
\label{eq:z3}
\end{equation}
for $\abs{z}<1$. This is the ``abstract model'' for the operator \eqref{eq:x8}. 
Observe that for $\Sigma=S$, the operator $\calU$ is just the identity operator, see \eqref{eq:z6}.
By definition, $\calU$ is a partial isometry, 
\[
\calU: \Sigma^m\1\mapsto z^m, \quad m\geq0,
\]
with the initial subspace $\calH_{\rm cnu}$ and the final subspace $L^2_+(\bbT)$. In other words, $\calU$ maps 
$\calH_{\rm cnu}$ isometrically onto $L^2_+(\bbT)$ and vanishes on $\calH_{\rm unit}$:
\begin{equation}
\norm{\calU f}=\norm{P_{\rm cnu}f}, \quad 
\Ker\calU=\calH_{\rm unit}.
\label{eq:z9a}
\end{equation}
The following statement is immediate from the Wold decomposition (Proposition~\ref{prp:z0}). It was identified in \cite{GL1} as an important tool in this circle of problems and called \emph{the stability principle}.
%%%%%%%%%%%%%%%%%%%%%%%%%%%%%%
\begin{proposition}[The stability principle \cite{GL1}]
\label{prp:z2}
%%%%%%%%%%%%%%%%%%%%%%%%%%%%%%
Let $\Sigma$ be an isometry satisfying \eqref{eq:z1a} in $L^2_+(\bbT)$. Then the operator $\calU$ defined by \eqref{eq:z3} is a partial isometry on $L^2_+(\bbT)$, with the initial subspace $\calH_{\rm cnu}$ 
(see \eqref{eq:z8}) and the final subspace the whole of $L^2_+(\bbT)$. The following statements are equivalent: 
\begin{enumerate}[\rm (i)]
\item
$\calU$ is unitary;
\item
$\Ker \calU=\{0\}$;
\item
$\lim_{m\to\infty}\norm{(\Sigma^*)^m f}=0$ for all $f\in L^2_+(\bbT)$;
\item
$\calH_{\rm unit}=\{0\}$.
\end{enumerate}
\end{proposition}

We collect the properties of $\calU$ that will be useful in what follows. 
\begin{proposition}\label{prp:z3}
Assume the hypotheses of Proposition~\ref{prp:z2}. Then:
\begin{enumerate}[\rm (i)]
\item
The commutation relation 
\begin{equation}
S^*\calU=\calU\Sigma^*
\label{eq:e4}
\end{equation}
holds true. 
\item
We have 
\[
\calU\1=\1.
\]
\item
We have 
\begin{equation}
\jap{\calU f,\1}=\jap{f,\1}, \quad f\in L^2_+(\bbT),
\label{eq:z4}
\end{equation}
and in particular $\Ker\calU\perp\1$. 
\item
If $\Sigma f=\lambda f$ with $\abs{\lambda}=1$, then $\calU f=0$ and $\jap{f,\1}=0$. 
\end{enumerate}
\end{proposition}
\begin{proof}
Properties (i), (ii) and (iii) follow directly from the definition of $\calU$. (iv) follows from the fact that $f\in\calH_{\rm unit}$. 
\end{proof}
The commutation relation \eqref{eq:e4} shows that $\calU$ restricted to $\calH_{\rm cnu}$ is a unitary equivalence between $\Sigma_{\rm cnu}$ and $S$. In particular, if $\Ker\calU=\{0\}$, then $\Sigma$ is unitarily equivalent to $S$.

%%%%%%%%%%%%%%%%%%%%%%%%%%%%%%%%%%%%%%
%%%%%%%%%%%%%%%%%%%%%%%%%%%%%%%%%%%%%%
\section{The Benjamin--Ono equation}\label{sec:d}
%%%%%%%%%%%%%%%%%%%%%%%%%%%%%%%%%%%%%%
%%%%%%%%%%%%%%%%%%%%%%%%%%%%%%%%%%%%%%

We consider the Benjamin--Ono equation \eqref{eq:x1} with $u:\bbR\times\bbT\to\bbR$ and real-valued initial data $u_0\in C^\infty(\bbT)$. 
As in Section~\ref{sec:x}, we set $v=\Pi u$, $v_0=\Pi u_0$; since $u$ is real-valued, it is uniquely determined from its analytic part $v$ by \eqref{eq:z7}.  

We recall the following known facts (here the first statement is from \cite{Saut} and the second one is from \cite{G1}). 
\begin{proposition}\cite{Saut,G1}
\label{prp:d0}
For every real-valued $u_0\in C^\infty(\bbT)$, the equation \eqref{eq:x1} has a unique global solution $u\in C^\infty(\bbR\times\bbT)$ with $u(0)=u_0$, and 
\[
\Pi u(t)=\calU(t)v_0, \quad t\in\bbR.
\]
\end{proposition}
Since the $L^2$-norm and the mean of $u$ are integrals of motion, it follows (see Section~\ref{sec:x3}) that $\norm{\calU(t)v_0}=\norm{v_0}$ for all $t\in\bbR$. Theorem~\ref{thm:d1} below shows more: the operator $\calU(t)$ is unitary. 
\begin{theorem}\label{thm:d1}
For all real-valued $u_0\in C^\infty(\bbT)$ and all $t\in\bbR$, the operator $\calU(t)$ for the (BO) equation is unitary.
\end{theorem}
\begin{proof}
We check the hypotheses of Theorem~\ref{thm:a1}. Let $L=L_{u_0}=D-T_{u_0}$ (see Section~\ref{sec:x4}). Since $D\geq0$ and $T_{u_0}$ is bounded, $L$ is self-adjoint and lower semi-bounded on $\Dom L=\Dom D$. The shift $S$ maps $\Dom D$ into itself, and $\ee^{-\ii t\calL_{u_0}}$ maps $\Dom L$ into itself; hence so does $\Sigma$. The commutator $L\Sigma-\Sigma L$ is bounded by \eqref{eq:x15a}, and $\Delta=I$ by \eqref{eq:x15aa}. Thus Theorem~\ref{thm:a1} applies with $a=1$, $K=0$, and so $\calH_{\rm unit}=\{0\}$. By Proposition~\ref{prp:z2}, $\calU(t)$ is unitary.
\end{proof}

%%%%%%%%%%%%%%%%%%%%%%%%%%%%%%%%%%%%%%
%%%%%%%%%%%%%%%%%%%%%%%%%%%%%%%%%%%%%%
\section{The Calogero--Sutherland derivative NLS equation}\label{sec:c}
%%%%%%%%%%%%%%%%%%%%%%%%%%%%%%%%%%%%%%
%%%%%%%%%%%%%%%%%%%%%%%%%%%%%%%%%%%%%%

\subsection{The set-up}\label{sec:c1}
We consider the Calogero--Sutherland equation \eqref{eq:x2} with $u:\bbR\times\bbT\to\bbC$. As in Section~\ref{sec:x4}, we restrict to chiral initial data $u_0\in L^2_+(\bbT)\cap C^\infty(\bbT)$; thus $v=u$ and $v_0=u_0$. The explicit formula \eqref{eq:x8} for (CS) was established in \cite{B}. We recall the following known facts.
\begin{proposition}\cite{B,ChenL}
\label{prp:c0}
Let $u_0\in L^2_+(\bbT)\cap C^\infty(\bbT)$. 
\begin{enumerate}[\rm (i)]
\item
The equation \eqref{eq:x2} has a unique smooth solution $u$ with $u(0)=u_0$ on a maximal open interval $J\ni0$, and $u(t)=\calU(t)u_0$ for $t\in J$.
\item
$J=\bbR$ in the defocusing case, and in the focusing case if $\norm{u_0}<1$.
\item
We have
\begin{align*}
\sup J&=\inf\{t>0: \norm{\calU(t)u_0}<\norm{u_0}\}, 
\\
\inf J&=\sup\{t<0: \norm{\calU(t)u_0}<\norm{u_0}\},
\end{align*}
and if $\sup J<\infty$ (resp. $\inf J>-\infty$), then the infimum (resp. supremum) on the right-hand side is attained.
\end{enumerate}
\end{proposition}
In the notation of Section~\ref{sec:x4}, we have $T_*=\sup J$, i.e. $[0,T_*)=J\cap[0,\infty)$. 
In \cite{ChenL}, part (iii) is stated in terms of the strong stability of the powers of $\Sigma^*=\ee^{\ii t\calL_{u_0}}S^*$ applied to $u_0$; by the stability identity \cite[Lemma~8.1]{GL1}, this is equivalent to the above formulation.

\subsection{The bound on $\dim\Ker\calU$}\label{sec:c2}

\begin{theorem}\label{thm:c1}
Let $u_0\in L^2_+(\bbT)\cap C^\infty(\bbT)$ and $t\in\bbR$. 
\begin{enumerate}[\rm (i)]
\item
In the defocusing (CS$-$) case, $\calU(t)$ is unitary. 
\item
In the focusing (CS$+$) case,
\[
\dim\Ker\calU(t)\leq \norm{S^*u_0}^2.
\]
In particular, $\calU(t)$ is unitary if $\norm{S^*u_0}<1$. 
\end{enumerate}
\end{theorem}
\begin{proof}
We check the hypotheses of Theorem~\ref{thm:a1} with $L=L_{u_0}=D\mp T_{u_0}T_{u_0}^*$. Hypotheses (1) and (2) are verified exactly as in the proof of Theorem~\ref{thm:d1}, with the bounded operator $T_{u_0}$ replaced by $T_{u_0}T_{u_0}^*$ and \eqref{eq:x15a} replaced by \eqref{eq:x15b}. By \eqref{eq:x15bb} (recall that $v_0=u_0$), 
\[
\Delta=I\mp\jap{\cdot,\Sigma^*u_0}\Sigma^*u_0.
\]

\emph{Defocusing case (lower sign):} here $\Delta\geq I$, so Theorem~\ref{thm:a1} applies with $a=1$ and $K=0$. Thus $\calH_{\rm unit}=\{0\}$, and $\calU$ is unitary by Proposition~\ref{prp:z2}. 

\emph{Focusing case (upper sign):} here Theorem~\ref{thm:a1} applies with $a=1$ and $K=\jap{\cdot,\Sigma^*u_0}\Sigma^*u_0$. Since $\Sigma^*=\ee^{\ii t\calL_{u_0}}S^*$, we have 
\[
\Tr K=\norm{\Sigma^*u_0}^2=\norm{S^*u_0}^2,
\]
and the claim follows from \eqref{eq:a11}, since $\Ker\calU=\calH_{\rm unit}$ by Proposition~\ref{prp:z2}.
\end{proof}

With a little more effort, part (ii) of the theorem can be sharpened as follows. 

\begin{theorem}\label{thm:c3}
Let $u_0\in L^2_+(\bbT)\cap C^\infty(\bbT)$ and $t\in\bbR$, and consider the focusing case. If $S^*u_0\neq0$, then
\[
\dim\Ker\calU(t)<\norm{S^*u_0}^2.
\]
In particular, $\calU(t)$ is unitary if $\norm{S^*u_0}\leq1$.
\end{theorem}
This result slightly improves on the non-existence of minimal mass blow-up solution announced in Remark 2 following Theorem 1.1  in \cite{ChenL}. The proof is given in Section~\ref{sec:c4}; it relies on Theorem~\ref{thm:c2} below.

\subsection{Quantised loss of mass in the focusing case}\label{sec:c3}
The following theorem was first observed in \cite{ChenL} for finite-gap initial data, leading to the first examples of smooth solutions which blow up in finite time.
\begin{theorem}\label{thm:c2}\cite[Lemma~4.1 and Theorem~1.1]{ChenL}
Let $u_0\in L^2_+(\bbT)\cap C^\infty(\bbT)$, and consider the focusing case. 
\begin{enumerate}[\rm (i)]
\item
We have the virial-type identity
\begin{equation}
\Sigma f=\lambda f, \quad \abs{\lambda}=\norm{f}=1 \quad\Rightarrow\quad
\abs{\jap{f,u_0}}=1.
\label{eq:c2d}
\end{equation}
\item
We have the identity
\begin{equation}
\norm{\calU u_0}^2=\norm{u_0}^2-\dim\Ker\calU.
\label{eq:c2e}
\end{equation}
In particular, if $\norm{\calU u_0}=\norm{u_0}$, then $\calU$ is unitary. 
\end{enumerate}
\end{theorem}
\begin{proof}
(i) By Theorem~\ref{thm:a3} and \eqref{eq:x15bb}, we find
\[
0=\jap{\Delta f,f}=\norm{f}^2-\abs{\jap{f,\Sigma^*u_0}}^2=1-\abs{\jap{f,u_0}}^2,
\]
as required.

(ii) By Theorem~\ref{thm:c1}, the unitary operator $\Sigma_{\rm unit}$ acts in a finite-dimensional space, and so $\calH_{\rm unit}$ has an orthonormal basis $f_1,\dots,f_N$, $N=\dim\calH_{\rm unit}$, consisting of eigenvectors of $\Sigma_{\rm unit}$. By \eqref{eq:c2d}, we have $\abs{\jap{f_n,u_0}}=1$ for all $n=1,\dots,N$, and therefore 
\begin{equation}
\norm{P_{\rm unit} u_0}^2
=
\sum_{n=1}^N\abs{\jap{f_n,u_0}}^2
=N=\dim\calH_{\rm unit}.
\label{eq:c2g}
\end{equation}
Since, by the stability principle (Proposition~\ref{prp:z2}),
\[
\norm{\calU u_0}^2=\norm{P_{\rm cnu}u_0}^2=\norm{u_0}^2-\norm{P_{\rm unit}u_0}^2,
\]
we arrive at \eqref{eq:c2e}. 
The last claim again follows immediately from the stability principle.
\end{proof}
\begin{remark*}
In the example studied in \cite{ChenL}, one can show that the set of times $t$ such that $\calU(t)$ is not unitary is a discrete subset of the real line --- in fact one can even prove that, in each connected component of the complement to this discrete subset, $t\mapsto \calU(t)u_0$ is a smooth solution of (CS$+$). This is in stark contrast with the case of the Burgers equation studied in the next section.
\end{remark*}

\subsection{Proof of Theorem~\ref{thm:c3}}\label{sec:c4}
In addition to Theorem~\ref{thm:c2}, we need a lemma on invariant subspaces of $\Sigma^*$. This lemma does not depend on the particular equation: it holds for $\Sigma=S\ee^{-\ii t\calL_{u_0}}$ in each of the cases (BO), (CS$\pm$), (Bu). It will also be used in Section~\ref{sec:e}.
\begin{lemma}\label{lma:e3}
Let $\calM\subset\calH_{\rm unit}$ be a closed subspace such that $\Sigma^*\calM\subset\calM$ and $L_{u_0}\calM\subset\calM$. Assume in addition that either $L_{u_0}$ is bounded, or $\calM$ is finite-dimensional and $\calM\subset\Dom L_{u_0}$. Then $\calM=\{0\}$.
\end{lemma}
\begin{proof}
\emph{Step 1:}
In both cases, $\calM$ reduces $L_{u_0}$: if $L_{u_0}$ is bounded, this follows from the self-adjointness of $L_{u_0}$ and the invariance of $\calM$; in the second case, the restriction of $L_{u_0}$ onto $\calM$ is a symmetric operator in a finite-dimensional space, and so $\calM$ has an orthonormal basis of eigenvectors of $L_{u_0}$. Hence $\calM$ is invariant under all bounded functions of $L_{u_0}$. By \eqref{eq:x16a}, $\calL_{u_0}$ is an affine function of $L_{u_0}$, and so $\calM$ is invariant under $\ee^{-\ii t\calL_{u_0}}$. Since $\Sigma^*=\ee^{\ii t\calL_{u_0}}S^*$, we find
\[
S^*\calM=\ee^{-\ii t\calL_{u_0}}\Sigma^*\calM\subset\ee^{-\ii t\calL_{u_0}}\calM\subset \calM.
\]
Further, $\calM\subset\calH_{\rm unit}$ and $\1\in\calH_{\rm cnu}$ (see \eqref{eq:z8}), and so $\calM\perp\1$.

\emph{Step 2:}
Let $f\in \calM$; then for all $n\geq0$ we have $(S^*)^n f\in \calM$, and therefore 
\[
\widehat{f}(n)=\jap{f,S^n\1}=\jap{(S^*)^nf,\1}=0,
\]
and so $f=0$.  We conclude that $\calM=\{0\}$. 
\end{proof}

\begin{proof}[Proof of Theorem~\ref{thm:c3}]
If $\norm{S^*u_0}^2$ is not an integer, the claim follows from Theorem~\ref{thm:c1}(ii), since $\dim\Ker\calU$ is an integer. Thus it suffices to consider the case $\norm{S^*u_0}^2=N$ with an integer $N\geq1$. Write $L=L_{u_0}$. We use \eqref{eq:x15bb} (with the upper sign and $v_0=u_0$):
\begin{equation}
\Sigma^*L\Sigma=L+I-\jap{\cdot,\Sigma^*u_0}\Sigma^*u_0,
\qquad
\norm{\Sigma^*u_0}^2=\norm{S^*u_0}^2=N.
\label{eq:c2f}
\end{equation}
By Theorem~\ref{thm:c1}, $\dim\calH_{\rm unit}\leq N$. Assume that $\dim\calH_{\rm unit}=N$; we will arrive at a contradiction.

\emph{Step 1: $\Sigma^*u_0\in\calH_{\rm unit}$.}
By \eqref{eq:c2g}, $\norm{P_{\rm unit}u_0}^2=\dim\calH_{\rm unit}=N$. Since $P_{\rm unit}$ commutes with $\Sigma^*$ and $\Sigma^*$ is unitary on $\calH_{\rm unit}$, we find
\[
\norm{P_{\rm unit}\Sigma^*u_0}^2=\norm{\Sigma^*P_{\rm unit}u_0}^2=\norm{P_{\rm unit}u_0}^2=N=\norm{\Sigma^*u_0}^2.
\]
It follows that $\Sigma^*u_0\in\calH_{\rm unit}$.

\emph{Step 2: $\calH_{\rm unit}\subset\Dom L$.}
Let $\calM_0=\Span\{\Sigma^m\Sigma^*u_0: m\geq0\}$. By Step 1 and the invariance of $\calH_{\rm unit}$ under $\Sigma$, we have $\calM_0\subset\calH_{\rm unit}$. Further, $\calM_0\subset\Dom L$, because $\Sigma^*u_0=\ee^{\ii t\calL_{u_0}}S^*u_0\in\Dom L$ (as $u_0$ is smooth) and $\Sigma$ maps $\Dom L$ into itself (see the proof of Theorem~\ref{thm:c1}). 
Clearly, $\calM_0$ is invariant under $\Sigma$; since $\Sigma_{\rm unit}$ is unitary on the finite-dimensional space $\calH_{\rm unit}$, the orthogonal complement $\calH_{\rm unit}\ominus\calM_0$ is also invariant under $\Sigma$. If it were non-trivial, it would contain a normalised eigenvector $f$ of $\Sigma$, $\Sigma f=\lambda f$, $\abs{\lambda}=1$, with $f\perp\Sigma^*u_0$. This is impossible, since $\abs{\jap{f,\Sigma^*u_0}}=\abs{\jap{\Sigma f,u_0}}=\abs{\jap{f,u_0}}=1$ by \eqref{eq:c2d}. Hence $\calH_{\rm unit}=\calM_0\subset\Dom L$.

\emph{Step 3: $L\calH_{\rm unit}\subset\calH_{\rm unit}$.}
Let $f_1,\dots,f_N$ be an orthonormal basis of $\calH_{\rm unit}$ consisting of eigenvectors of $\Sigma$, $\Sigma f_n=\lambda_nf_n$, $\abs{\lambda_n}=1$. By Step 2, $f_n\in\Dom L$; applying the commutation relation \eqref{eq:c2f} to $f_n$, we find
\[
\lambda_n\Sigma^*Lf_n=Lf_n+f_n-\jap{f_n,\Sigma^*u_0}\Sigma^*u_0.
\]
The projection $P_{\rm cnu}$ commutes with $\Sigma^*$ (Proposition~\ref{prp:z0}) and annihilates both $f_n$ and $\Sigma^*u_0$ (by Step 1). Thus $g_n=P_{\rm cnu}Lf_n$ satisfies $\Sigma^*g_n=\overline{\lambda_n}g_n$, hence $\norm{(\Sigma^*)^mg_n}=\norm{g_n}$ for all $m$ and $g_n\in\calH_{\rm unit}$ by \eqref{eq:z2a}. Since also $g_n\in\calH_{\rm cnu}$, we get $g_n=0$, i.e. $Lf_n\in\calH_{\rm unit}$.

\emph{Step 4.}
The subspace $\calM=\calH_{\rm unit}$ is invariant under $\Sigma^*$, finite-dimensional, contained in $\Dom L$ (Step 2) and invariant under $L$ (Step 3). By Lemma~\ref{lma:e3}, $\calH_{\rm unit}=\{0\}$, contrary to $N\geq1$.
\end{proof}

%%%%%%%%%%%%%%%%%%%%%%%%%%%%%%%%%%%%%%
%%%%%%%%%%%%%%%%%%%%%%%%%%%%%%%%%%%%%%
\section{The Burgers equation}\label{sec:e}
%%%%%%%%%%%%%%%%%%%%%%%%%%%%%%%%%%%%%%
%%%%%%%%%%%%%%%%%%%%%%%%%%%%%%%%%%%%%%

\subsection{The set-up}
We consider the Burgers equation \eqref{eq:x3} with $u:\bbR\times\bbT\to\bbR$ and real-valued initial data $u_0\in C^\infty(\bbT)$. To avoid trivialities, we will assume throughout that $u_0$ is not a constant. As in Section~\ref{sec:x}, we set $v_0=\Pi u_0$. 

We interpret the dynamics of (Bu) through the zero-dispersion limit \eqref{eq:x4} of (BO): the solution $u^\eps(t)$ of \eqref{eq:x4} with $u^\eps(0)=u_0$ converges weakly in $L^2(\bbT)$, as $\eps\to0$, to a function $u^*(t,\cdot)$, the \emph{zero-dispersion limit}. The zero-dispersion limit was first studied by Lax and Levermore in \cite{LL} for the KdV equation. For (BO), it was identified in \cite{MX} for bell-shaped initial data on the line and in \cite{G2} in general on the line; on the circle, it was identified in \cite{Gassot} for bell-shaped initial data and in \cite{Maehlen} in general. See the introduction of \cite{Maehlen} for a more detailed history. 

By \cite{Maehlen}, its positive-frequency part $v(t,\cdot)=\Pi u^*(t,\cdot)$ is given by the explicit formula \eqref{eq:x8} with the Lax operator
\[
\calL_u=2L_u=-2T_u.
\]
Let us denote
\begin{equation}
T_+ =-\frac1{2\min_{x\in \bbT} u_0'(x)},\quad T_-=-\frac1{2\max_{x\in \bbT} u_0'(x)},
\label{eq:e17a}
\end{equation}
so that $T_-<0<T_+$. For $t$ in the interval $(T_-,T_+)$, a classical solution $u$ to (Bu) exists, is unique and can be constructed by the method of characteristics; we briefly recall this in Section~\ref{sec:e2}. 
Outside $[T_-,T_+]$, the characteristics cross and the classical solution fails to exist. 

The main results of this section are as follows:
\begin{itemize}
\item
For all $t\in[T_-,T_+]$, the operator $\calU(t)$ is unitary, and for $t\in (T_-,T_+)$, we have $\calU(t)v_0=\Pi u(t)$, where $u$ is the unique classical solution of (Bu).
\item
For all $t\notin[T_-,T_+]$, the operator $\calU(t)$ is not unitary, with an infinite-dimensional kernel, and $\norm{\calU(t)v_0}<\norm{v_0}$. 
\item
For all $t\notin[T_-,T_+]$, the spectrum of $\Sigma_{\rm unit}$ is purely absolutely continuous. 
\end{itemize}

In this section we use a mixture of methods. In Sections~\ref{sec:e2}--\ref{sec:e7} we use the explicit formula of M{\ae}hlen \cite{Maehlen} and PDE arguments, while in Sections~\ref{sec:e4}--\ref{sec:e8} we work directly with the structure of $\calU(t)$ using only operator-theoretic input. The main purpose of this section is illustrative: we view \eqref{eq:x3} as an interesting example of an integrable equation with a structure completely different from either (BO) or (CS).

\subsection{The classical solution and the conservation of mass before the singularity}
\label{sec:e2}

We start by summarising the classical method of characteristics applied to \eqref{eq:x3}, see e.g. \cite[Section~3.4.1]{Evans}. We use the notation \eqref{eq:e17a}. 

%%%%%%%%%%%%%%%%%%%
\begin{proposition}\label{prp:classical}
%%%%%%%%%%%%%%%%%%%
Assume $u_0\in C^\infty(\bbT)$ is non-constant. 
Then there exists a unique solution $u\in C^\infty((T_-,T_+)\times\bbT,\bbR)$ of \eqref{eq:x3} such that $u(0,x)=u_0(x)$. This solution satisfies the implicit equation
\begin{equation}
u(t,x)=u_0(x-2tu(t,x))
\label{eq:e23}
\end{equation}
and the conservation laws
\begin{align}
\int_0^{2\pi} u(t,x)\, \dd x=\int_0^{2\pi}  u_0(x)\, \dd x
\quad \text{ and }\quad
\int_0^{2\pi}  u(t,x)^2\, \dd x=\int_0^{2\pi}  u_0(x)^2\, \dd x,
\label{eq:consL2}
\end{align}
for all $t \in (T_-,T_+)$. 
The norm $\norm{\partial_xu(t,\cdot )}_{L^\infty}$ tends to infinity as $t$ approaches $T_+$ or $T_-$. 
\end{proposition}

\begin{proof}
For $t\in(T_-,T_+)$ we have $1+2tu_0'>0$ by the definition of $T_\pm$, and so the map $y\mapsto y+2tu_0(y)$ is a strictly increasing diffeomorphism of $\bbR$, i.e. the characteristics do not cross. Hence the method of characteristics yields a unique smooth solution $u$ on $(T_-,T_+)\times\bbT$, which is constant along the characteristics:
\begin{equation}
u(t,y+2tu_0(y))=u_0(y), \quad y\in\bbR.
\label{eq:e30}
\end{equation}
The implicit equation \eqref{eq:e23} follows from \eqref{eq:e30}. The conservation laws \eqref{eq:consL2} hold because the time derivatives of the left-hand sides are easily seen to vanish by using the equation. Finally, differentiating \eqref{eq:e30} with respect to $y$, we obtain 
\[ 
(1+2tu_0'(y))\,\partial_xu(t,y+2tu_0(y))=u_0'(y).
\]
As $t\to T_+$, the factor $1+2tu_0'(y)$ tends to $0$ at the minimum point $y$ of $u_0'$, where $u_0'(y)<0$; hence $\norm{\partial_xu(t,\cdot)}_{L^\infty}\to\infty$, and similarly as $t\to T_-$.
\end{proof}
Below we refer to $u$ of the above proposition as a \emph{classical solution}. 
We further recall the formula of M{\ae}hlen \cite{Maehlen} for $\calU(t)v_0$. 
For $a,y\in\bbR$ we denote 
\begin{equation}
\chi(a,y)=
\begin{cases}
1 & \text{ if } 0<y<a,
\\
-1 & \text{ if } a<y<0,
\\
0 & \text{ otherwise.}
\end{cases}
\label{eq:e30a}
\end{equation}
Clearly, we have 
\begin{equation}
\int_\bbR\chi(a,y)\,\dd y=a, \quad a\in\bbR.
\label{eq:e24}
\end{equation}
%%%%%%%%%%%%%%%%%%%
\begin{proposition}\cite{Maehlen}
%%%%%%%%%%%%%%%%%%%
\label{prp:e3}
Assume $u_0\in C^\infty(\bbT)$ is non-constant. 
For every $t\in\bbR$, we have
\begin{equation}
\calU(t)v_0=\Pi u^*(t),
\quad\text{ where }\quad
u^*(t,x)=\int_\bbR\chi(u_0(x-2ty),y)\,\dd y;
\label{eq:e21}
\end{equation}
here $u_0$ is regarded as a $2\pi$-periodic function on $\bbR$. For $t\in(T_-,T_+)$, the function $u^*$ coincides with the classical solution. The function $t\mapsto \norm{\calU(t)v_0}$ is continuous in $t\in\bbR$. 
\end{proposition}
\begin{proof}
The right-hand side of \eqref{eq:x8} (with $\calL_{u_0}=-2T_{u_0}$) is \cite[formula (15)]{Maehlen}, and its identification with $\Pi u^*(t)$ is established in \cite[Sections~2.3--3.2]{Maehlen} (see Proposition~2.5, Proposition~3.1, Lemma~3.3 and the proof of Theorem~1.1 there) by expanding both sides in powers of $t$. 

The identity $u=u^*$ is briefly explained at the beginning of Section~2.3 and the proof of Theorem~1.2(5) of \cite{Maehlen}; for clarity, let us briefly repeat these arguments. For $t\in(T_-,T_+)$ and $x\in\bbR$, the function $y\mapsto y-u_0(x-2ty)$ is strictly increasing (its derivative is positive by the definition of $T_\pm$) and vanishes at $y=u(t,x)$ (by \eqref{eq:e23}). Thus, $y-u_0(x-2ty)$ has the same sign as $y-u(t,x)$ for all $y\neq u(t,x)$. By the definition of $\chi$, this gives 
\[
\chi(u_0(x-2ty),y)=\chi(u(t,x),y), \quad y\neq u(t,x).
\]
Integrating over $y$ and using \eqref{eq:e24}, we obtain that $u=u^*$.

Finally, the continuity of $\norm{\calU(t)v_0}$ is a consequence of \cite[Theorem~1.2]{Maehlen}, but it can also be easily derived from the explicit formula \eqref{eq:e21} for $u^*$. 
\end{proof}

%%%%%%%%%%%%%%%%%%%
\begin{proposition}\label{prp:unitaritytimes}
%%%%%%%%%%%%%%%%%%%
Assume $u_0\in C^\infty(\bbT)$ is non-constant. Then
for every $t\in[T_-,T_+]$, we have 
\[
\norm{\calU(t)v_0}=\norm{v_0}.
\]
\end{proposition}
\begin{proof} 
By using \eqref{eq:z7} we see that 
\begin{equation}
2\norm{\Pi w}^2
=
\norm{w}^2+\abs{\jap{w,\1}}^2
\label{eq:e34}
\end{equation}
for any real-valued function $w$ on $\bbT$. 
Thus, the conservation laws \eqref{eq:consL2} give
\[
\norm{\Pi u(t)}=\norm{\Pi u_0}, \quad t\in(T_-,T_+)
\]
for the classical solution $u$. By Proposition~\ref{prp:e3}, we have $\calU(t)v_0=\Pi u^*(t)=\Pi u(t)$ for $t\in(T_-,T_+)$, and so
\[
\norm{\calU(t)v_0}=\norm{v_0}, \quad t\in(T_-,T_+). 
\] 
By the continuity in $t$, the same is true at the endpoints $T_-$, $T_+$.
\end{proof}
Below we shall see that this implies the unitarity of $\calU(t)$ for all $t\in[T_-,T_+]$. It is convenient to postpone this argument until Section~\ref{sec:e6}.

%%%%%%%%%%%%%%%%%%%%%%%%%%%%%%
\subsection{Loss of mass after the singularity}
\label{sec:e7}
%%%%%%%%%%%%%%%%%%%%%%%%%%%%%%
Here, using formula \eqref{eq:e21}, we prove that $\calU(t)$ is non-unitary for all $t$ outside $[T_-,T_+]$. The following lemma is a particular case of Brenier's lemma from the kinetic theory of scalar conservation laws; see e.g. \cite{Brenier} or \cite[Chapter 2]{Perthame}. 

%%%%%%%%%%%%%%%%%%%
\begin{lemma}\label{lma:e7}
%%%%%%%%%%%%%%%%%%%
Let $M>0$, and let $\varphi$ be a measurable function on $\bbR$ which vanishes outside $[-M,M]$ and satisfies
\begin{equation}
0\leq \operatorname{sgn}(y)\,\varphi(y)\leq 1\quad \text{ for a.e. } y\in\bbR.
\label{eq:e32}
\end{equation}
Put $a=\int_\bbR\varphi(y)\,\dd y$. Then 
\[
a^2\leq\int_\bbR 2y\,\varphi(y)\,\dd y,
\]
with equality if and only if $\varphi=\chi(a,\cdot)$ a.e., where $\chi$ is as in \eqref{eq:e30a}. 
\end{lemma}
\begin{proof}
Put $\psi=\varphi-\chi(a,\cdot)$. By \eqref{eq:e24}, we have 
\[
\int_\bbR\psi(y)\,\dd y=a-a=0.
\] 
Moreover, a direct computation (valid for either sign of $a$) gives
\begin{equation}
\int_\bbR 2y\,\chi(a,y)\,\dd y=a^2, \quad a\in\bbR.
\label{eq:e31}
\end{equation}
Combining these two identities, we obtain 
\begin{equation}
\int_\bbR 2y\,\varphi(y)\,\dd y-a^2=\int_\bbR 2y\,\psi(y)\,\dd y=\int_\bbR 2(y-a)\,\psi(y)\,\dd y.
\label{eq:e31a}
\end{equation}
Condition \eqref{eq:e32} means that $-\1_{(-\infty,0)}\leq\varphi\leq\1_{(0,\infty)}$ a.e. (here and below $\1_A$ is the characteristic function of the set $A$). On the other hand, by the definition of $\chi$, the function $\chi(a,\cdot)$ coincides with the lower bound $-\1_{(-\infty,0)}$ on $(a,\infty)$ and with the upper bound $\1_{(0,\infty)}$ on $(-\infty,a)$. Hence $\psi=\varphi-\chi(a,\cdot)\geq0$ a.e. on $(a,\infty)$ and $\psi\leq0$ a.e. on $(-\infty,a)$.
Thus $(y-a)\psi(y)\geq0$ for a.e. $y$, and so the integral on the right-hand side of \eqref{eq:e31a} is non-negative, and it vanishes if and only if $\psi=0$ a.e. 
\end{proof}

%%%%%%%%%%%%%%%%%%%
\begin{proposition}\label{prp:e8}
%%%%%%%%%%%%%%%%%%%
Assume $u_0\in C^\infty(\bbT)$ is non-constant, and let $u^*$ be as in \eqref{eq:e21}. Then $\norm{u^*(t)}<\norm{u_0}$ for every $t\notin[T_-,T_+]$. 
\end{proposition}
\begin{proof}
Fix $t\notin[T_-,T_+]$ and let $M=\max\abs{u_0}$. For $x\in\bbR$, we write
\[
\varphi_x(y)=\chi(u_0(x-2ty),y),
\qquad
m(x)=\int_\bbR 2y\,\varphi_x(y)\,\dd y.
\]

\emph{Step 1: the inequality.} 
By the definition \eqref{eq:e30a} of $\chi$, the function $\varphi_x$ satisfies \eqref{eq:e32} and vanishes outside $[-M,M]$. By the definition \eqref{eq:e21} of $u^*$, we have $u^*(t,x)=\int_\bbR\varphi_x(y)\,\dd y$, and so Lemma~\ref{lma:e7} gives
\begin{equation}
u^*(t,x)^2\leq m(x), \quad x\in\bbR.
\label{eq:e33}
\end{equation}

\emph{Step 2: integration over $x$.}
Since $u_0$ is $2\pi$-periodic, we have 
\[
\int_0^{2\pi}\chi(u_0(x-2ty),y)\, \dd x
=
\int_0^{2\pi}\chi(u_0(x),y)\, \dd x
\]
for any fixed $y\in\bbR$. Using this and applying Fubini, we find 
\begin{align*}
\int_0^{2\pi}m(x)\,\dd x
&= \int_0^{2\pi} \int_\bbR 2y\,  \chi(u_0(x-2ty),y)\,\dd y\,\dd x
\\
&= \int_0^{2\pi} \int_\bbR 2y\,  \chi(u_0(x),y)\,\dd y\,\dd x
=\int_0^{2\pi}u_0(x)^2\,\dd x,
\end{align*}
where we have used \eqref{eq:e31} at the last step. 
Integrating \eqref{eq:e33} over $x\in[0,2\pi)$, we obtain $\norm{u^*(t)}\leq\norm{u_0}$. 
(This estimate is the case $p=2$ of \cite[Theorem~1.2(2)]{Maehlen}.)
It remains to show that the inequality in \eqref{eq:e33} is strict for all $x$ in some open interval. 

\emph{Step 3: strict inequality.}
We focus on the case $t>T_+$; the case $t<T_-$ is treated in the same way. 
By Lemma~\ref{lma:e7}, equality in \eqref{eq:e33} holds only if $\varphi_x=\chi(a,\cdot)$ a.e. for some $a\in\bbR$ (namely, $a=u^*(t,x)$). For every $a$, the function $\chi(a,\cdot)$ is non-increasing on $(0,\infty)$, where it equals $\1_{(0,a)}$. Thus it suffices to find an open interval $I$ such that, for every $x\in I$, the function $\varphi_x$ is not a.e.\ non-increasing on $(0,\infty)$. 

Let $f_x(y)=y-u_0(x-2ty)$. By the definition of $\chi$, we have 
\[
\varphi_x=\1_{\{f_x<0\}}\text{ on $(0,\infty)$.}
\]
% For $t\in[T_-,T_+]$ the function $f_x$ is non-decreasing, and so $\varphi_x$ is non-increasing on both half-lines; this is the case of the equality of norms. For $t\notin[T_-,T_+]$, the characteristics cross, and $f_x$ fails to be monotone for some $x$; we now make this precise. 
The open set $\{s\in\bbT: 1+2tu_0'(s)<0\}$ is non-empty (it contains the minimum point of $u_0'$), and $u_0'\neq0$ on this set; hence we can choose $s_0$ in this set with $y_0:=u_0(s_0)\neq0$. We assume that $y_0>0$; the case $y_0<0$ is analogous (by considering the half-line $(-\infty,0)$ in place of $(0,\infty)$). Set $x_0=s_0+2ty_0$. Then 
\[
f_{x_0}(y_0)=y_0-u_0(s_0)=0,
\qquad
f_{x_0}'(y_0)=1+2tu_0'(s_0)<0,
\]
and so there exists $\delta\in(0,y_0/2)$ with $f_{x_0}(y_0-\delta)>0>f_{x_0}(y_0+\delta)$. By continuity of $(x,y)\mapsto f_x(y)$, there exist open intervals $I\ni x_0$, $J_-\ni y_0-\delta$ and $J_+\ni y_0+\delta$, with $J_\pm\subset(0,\infty)$ and $J_-$ lying to the left of $J_+$, such that $f_x>0$ on $J_-$ and $f_x<0$ on $J_+$ for all $x\in I$. Thus, for every $x\in I$, we have $\varphi_x=0$ on $J_-$ and $\varphi_x=1$ on $J_+$, and so $\varphi_x$ is not a.e.\ non-increasing on $(0,\infty)$. Hence the inequality in \eqref{eq:e33} is strict on $I$, and integrating over $x$ we obtain $\norm{u^*(t)}<\norm{u_0}$.
\end{proof}

\begin{corollary}\label{cr:e6}
Assume $u_0\in C^\infty(\bbT)$ is non-constant.  
For every $t\notin[T_-,T_+]$, the operator $\calU(t)$ is non-unitary.
\end{corollary}
\begin{proof}
Let $t\notin[T_-,T_+]$. By Proposition~\ref{prp:e3} and \eqref{eq:z4},
\[
\jap{u^*(t),\1}=\jap{\Pi u^*(t),\1}=\jap{\calU(t)v_0,\1}=\jap{v_0,\1}=\jap{u_0,\1}
\]
(this can also be derived directly from the definition \eqref{eq:e21} of $u^*$ by integrating over $x$). Applying \eqref{eq:e34} to $w=u^*(t)$ and $w=u_0$ and using Proposition~\ref{prp:e8}, we obtain
\[
2\norm{\calU(t)v_0}^2=\norm{u^*(t)}^2+\abs{\jap{u_0,\1}}^2<\norm{u_0}^2+\abs{\jap{u_0,\1}}^2=2\norm{v_0}^2,
\]
and so $\calU(t)$ is not unitary.
\end{proof}

\subsection{The kernel of $\calU$ is either trivial or infinite-dimensional}
\label{sec:e4}
In the rest of this section, we use operator-theoretic methods. 
We write $L$ for $L_{u_0}=-T_{u_0}$; this is a bounded self-adjoint operator. Taking adjoints in \eqref{eq:x15c}, we obtain the commutation relation
\begin{equation}
\Sigma^*L=L\Sigma^*-\jap{\cdot,\1}\Sigma^*v_0,
\label{eq:e16}
\end{equation}
which is the starting point of all proofs in the rest of this section. 
Here it is more convenient to work with $\Sigma^*$ rather than with $\Sigma$, because our arguments are based on the invariance of subspaces under $\Sigma^*$ and on  Lemma~\ref{lma:e3}.

\begin{theorem}\label{thm:e1}
Let $u_0\in C^\infty(\bbT)$ be non-constant. Then $\Sigma$ has no eigenvalues. 
\end{theorem}

\begin{proof}[Proof of Theorem~\ref{thm:e1}]
Since $\Sigma$ is an isometry, all its eigenvalues lie on the unit circle. For $\abs{\lambda}=1$, denote 
\[
\calE_\lambda=\Ker(\Sigma-\lambda I)=\Ker(\Sigma^*-\overline{\lambda} I).
\]
We apply Lemma~\ref{lma:e3} with $\calM=\calE_\lambda$; recall that $L$ is bounded. 
We have $\Sigma^*\calE_\lambda\subset\calE_\lambda$; furthermore, for $f\in\calE_\lambda$, we have $\norm{(\Sigma^*)^mf}=\norm{f}$ for all $m\geq0$, and so $\calE_\lambda\subset\calH_{\rm unit}$ by \eqref{eq:z2a}. 
It remains to prove that $\calE_\lambda$ is invariant under $L$:
\begin{equation}
L\calE_\lambda\subset\calE_\lambda. 
\label{eq:e5}
\end{equation}
Let $f\in\calE_\lambda$. Since $f\in\calH_{\rm unit}$ and $\1\in\calH_{\rm cnu}$, we have $\jap{f,\1}=0$. Substituting $f$ into the commutation identity \eqref{eq:e16}, we find that the rank-one term vanishes, and so
\[
\Sigma^* L f=L \Sigma^*f=\overline{\lambda} L f,
\]
which gives $L f\in\calE_\lambda$. This shows the invariance \eqref{eq:e5}, and so $\calE_\lambda=\{0\}$ by Lemma~\ref{lma:e3}. 
\end{proof}

\begin{corollary}\label{cor:e1}
Let $u_0\in C^\infty(\bbT)$ be non-constant. Then the dimension of $\Ker\calU$ is either $0$ or $\infty$. 
\end{corollary}
\begin{proof}
By Proposition~\ref{prp:z2}, $\Ker\calU=\calH_{\rm unit}$, the unitary subspace of $\Sigma$. By Theorem~\ref{thm:e1}, the unitary operator $\Sigma_{\rm unit}$ has no eigenvalues. Since a unitary operator on a non-zero finite-dimensional space always has eigenvalues, $\calH_{\rm unit}$ is either trivial or infinite-dimensional. 
\end{proof}

\subsection{The commutation relation in block form}
In the rest of this section we use the commutation identity \eqref{eq:e16} written with respect to the Wold decomposition \eqref{eq:z2b}. We represent the operator $L$ in the block matrix form as 
\begin{equation}
L=\begin{pmatrix}
L_{11}&L_{12}
\\
L_{21}&L_{22}
\end{pmatrix},
\quad
L_{21}=L_{12}^*
\quad 
\text{ with respect to } L^2_+(\bbT)=\calH_{\rm cnu}\oplus\calH_{\rm unit}.
\label{eq:e14a}
\end{equation}
We recall that $\1\in\calH_{\rm cnu}$ (see \eqref{eq:z8}), and therefore the second column of the last (rank-one) term $-\jap{\cdot,\1}\Sigma^*v_0$ of \eqref{eq:e16} vanishes:
\begin{equation}
\begin{pmatrix}
\Sigma_{\rm cnu}^*&0
\\
0&\Sigma^*_{\rm unit}
\end{pmatrix}
\begin{pmatrix}
L_{11}&L_{12}
\\
L_{21}&L_{22}
\end{pmatrix}
=
\begin{pmatrix}
L_{11}&L_{12}
\\
L_{21}&L_{22}
\end{pmatrix}
\begin{pmatrix}
\Sigma_{\rm cnu}^*&0
\\
0&\Sigma^*_{\rm unit}
\end{pmatrix}
+
\begin{pmatrix}
*&0
\\
*&0
\end{pmatrix}.
\label{eq:e14}
\end{equation}
The bottom left entry of the last term in \eqref{eq:e14} is the rank-one operator $-\jap{\cdot,\1}P_{\rm unit}\Sigma^*v_0$, acting from $\calH_{\rm cnu}$ to $\calH_{\rm unit}$. We will use the bottom left entry of \eqref{eq:e14} in the proof of Theorem~\ref{prp:e6} and the right column of \eqref{eq:e14} in the proof of Theorem~\ref{thm:e4}.

\subsection{Preservation of $L^2$-mass of $v_0$}
\label{sec:e6}

\begin{theorem}\label{prp:e6}
Let $u_0\in C^\infty(\bbT)$ be non-constant. Then $\norm{\calU v_0}=\norm{v_0}$ if and only if $\calU$ is unitary. In particular, for $t\in[T_-,T_+]$ the operator $\calU$ is unitary. 
\end{theorem}
\begin{proof}
If $\calU$ is unitary, the identity $\norm{\calU v_0}=\norm{v_0}$ is obvious. Conversely, suppose $\norm{\calU v_0}=\norm{v_0}$. 
By \eqref{eq:z9a}, this means $v_0\in\calH_{\rm cnu}$, i.e. $P_{\rm unit}v_0=0$. Since $\calH_{\rm unit}$ reduces $\Sigma$, the projection $P_{\rm unit}$ commutes with $\Sigma^*$, and so 
\[
P_{\rm unit}\Sigma^*v_0=\Sigma^*P_{\rm unit}v_0=0.
\]
Thus, the bottom left entry $-\jap{\cdot,\1}P_{\rm unit}\Sigma^*v_0$ of the last term in \eqref{eq:e14} vanishes. 
Inspecting the bottom left entry of \eqref{eq:e14}, we find
\[
\Sigma_{\rm unit}^*L_{21}=L_{21}\Sigma_{\rm cnu}^*.
\]
Iterating, we find
\begin{equation}
(\Sigma_{\rm unit}^*)^m L_{21}=L_{21}(\Sigma_{\rm cnu}^*)^m, \quad m\geq0.
\label{eq:e15}
\end{equation}
By \eqref{eq:z2}, $(\Sigma_{\rm cnu}^*)^m\to0$ strongly as $m\to\infty$, and so the right-hand side of \eqref{eq:e15} converges to zero strongly. Since $(\Sigma_{\rm unit}^*)^m$ on the left-hand side is unitary, this implies that $L_{21}=0$.  By the self-adjointness of $L$, this also gives $L_{12}=0$.

We conclude that the block matrix \eqref{eq:e14a} of $L$ is diagonal, and so the subspace $\calH_{\rm unit}$ is invariant under $L$. It is also invariant under $\Sigma^*$. By Lemma~\ref{lma:e3}, we conclude that $\calH_{\rm unit}=\{0\}$, and so $\calU$ is unitary by Proposition~\ref{prp:z2}. 

Finally, by using Proposition~\ref{prp:unitaritytimes}, we obtain that $\calU$ is unitary for $t\in[T_-,T_+]$. 
\end{proof}

\subsection{Absolute continuity of $\Sigma_{\rm unit}$}
\label{sec:e8}

By using a slightly more elaborate argument, one can upgrade Theorem~\ref{thm:e1} to the following statement (which contains Theorem~\ref{thm:e1} as a particular case). 
\begin{theorem}\label{thm:e4}
Let $u_0\in C^\infty(\bbT)$ be non-constant. Then the unitary part of $\Sigma$ has no singular spectrum.
\end{theorem}
\begin{proof}
\emph{Reader's guide:} in the first three steps of the proof, we establish that the singular subspace of $\Sigma_{\rm unit}$ is invariant under the operator $L$. One should view this as a generalisation of the step \eqref{eq:e5} of the proof of Theorem~\ref{thm:e1}. It is more delicate and uses the right column of the block form \eqref{eq:e14} of the commutation identity and the F.~and M.~Riesz theorem. After that, the conclusion of the proof follows from Lemma~\ref{lma:e3}, just as in Theorem~\ref{thm:e1}.

\emph{Step 1: the right column of \eqref{eq:e14}.}
Since the second column of the last term in \eqref{eq:e14} vanishes, the top right and bottom right entries of \eqref{eq:e14} give
\begin{align}
\Sigma_{\rm cnu}^*L_{12}&=L_{12}\Sigma_{\rm unit}^*,
\label{eq:e6}
\\
\Sigma_{\rm unit}^*L_{22}&=L_{22}\Sigma_{\rm unit}^*.
\label{eq:e7}
\end{align}

\emph{Step 2: the use of the F.~and M.~Riesz theorem.}
Before proceeding, we need a short preliminary. We note that for any $a,b\in L^2_+(\bbT)$, we can write 
\begin{equation}
\jap{(S^*)^m a,b}=\int_{\bbT}\overline{z}^m \dd\nu(z), \quad m\geq0,
\label{eq:e8}
\end{equation}
where 
\[
\dd\nu(\ee^{\ii x})=a(\ee^{\ii x})\overline{b(\ee^{\ii x})}\frac{\dd x}{2\pi}
\]
is a complex-valued \emph{absolutely continuous} (ac) measure. 

We now return to our pair of equations \eqref{eq:e6}, \eqref{eq:e7}. We start with \eqref{eq:e6} and iterate:
\begin{equation}
(\Sigma_{\rm cnu}^*)^m L_{12}=L_{12}(\Sigma_{\rm unit}^*)^m, \quad m\geq0.
\label{eq:e9}
\end{equation}
Next, we recall that $\calU$ vanishes on $\calH_{\rm unit}$ (Proposition~\ref{prp:z2}) and therefore the commutation relation \eqref{eq:e4} can be written as
\[
S^*\calU=\calU\Sigma_{\rm cnu}^*\quad\text{ on }\quad\calH_{\rm cnu}.
\]
Thus, multiplying \eqref{eq:e9} by $\calU$ on the left, we find
\[
(S^*)^m\calU L_{12}=\calU L_{12}(\Sigma_{\rm unit}^*)^m.
\]
Let us take the sesquilinear form of the last identity on the pair of elements $g$, $f$, with $f\in L^2_+(\bbT)$
 and $g=L_{21}\calU^*f$:
\[
\jap{(S^*)^m\calU L_{12}L_{21}\calU^*f,f}
=
\jap{\calU L_{12}(\Sigma_{\rm unit}^*)^mg, f}
=\jap{(\Sigma_{\rm unit}^*)^mg, g}.
\]
We rewrite the last identity as
\[
\int_{\bbT}\overline{z}^m\dd\nu(z)=
\int_{\bbT}\overline{z}^m\dd\mu_g(z),\quad m\geq0,
\]
where 
$\nu$ is the ac complex-valued measure as in \eqref{eq:e8} for $a=\calU L_{12}L_{21}\calU^*f$, $b=f$, and $\mu_g$ is the spectral measure of the unitary operator $\Sigma_{\rm unit}$ on the element $g$. Rewrite the last identity in terms of the Fourier coefficients of the measures as
\[
\widehat{\nu}(m)-\widehat{\mu}_g(m)=0, \quad m\geq0.
\]
By the F.~and M.~Riesz theorem \cite{Katznelson}, this implies that the complex-valued measure $\nu-\mu_g$ is ac. Since $\nu$ is ac, this implies that $\mu_g$ is also ac. 

\emph{Step 3: the invariance of the singular subspace under $L$.}
We write $\calH_{\rm unit}=\calH_{\rm ac}\oplus\calH_{\rm sing}$ as the orthogonal sum of the ac and singular subspaces of $\Sigma_{\rm unit}$. Denote by $P_{\rm sing}$ the orthogonal projection onto $\calH_{\rm sing}$. 

Our conclusion that $\mu_g$ is ac means that 
\[
P_{\rm sing}g=P_{\rm sing}L_{21}\calU^*f=0.
\]
Recalling that $f\in L^2_+(\bbT)$ is arbitrary and $\calU^*:L^2_+(\bbT)\to \calH_{\rm cnu}$ is onto (Proposition~\ref{prp:z2}), we conclude that 
\[
P_{\rm sing}L_{21}=0.
\]
By taking adjoints, this gives
\begin{equation}
L_{12}P_{\rm sing}=0.
\label{eq:e10}
\end{equation}
Now we come back to the second commutation relation \eqref{eq:e7}. It tells us that the bounded self-adjoint operator $L_{22}$ commutes with the unitary operator $\Sigma_{\rm unit}^*$. Hence, it also commutes with all spectral projections of $\Sigma_{\rm unit}$, and we find 
\begin{equation}
L_{22}P_{\rm sing}=P_{\rm sing}L_{22}. 
\label{eq:e11}
\end{equation}
Finally, we combine \eqref{eq:e10} and \eqref{eq:e11}; this gives
\begin{equation}
L\calH_{\rm sing}\subset \calH_{\rm sing}.
\label{eq:e12}
\end{equation}

\emph{Step 4: concluding the proof.}
The subspace $\calH_{\rm sing}\subset\calH_{\rm unit}$ is closed and invariant under $\Sigma^*$ (it is a spectral subspace of the unitary operator $\Sigma_{\rm unit}$), and it is invariant under $L$ by \eqref{eq:e12}. By Lemma~\ref{lma:e3}, we conclude that $\calH_{\rm sing}$ is trivial. 
\end{proof}

%%%%%%%%%%%%%%%%%%%%%%%%%%%%%%%%%%%%%%
%%%%%%%%%%%%%%%%%%%%%%%%%%%%%%%%%%%%%%
\section{Concluding remarks}\label{sec:f}
%%%%%%%%%%%%%%%%%%%%%%%%%%%%%%%%%%%%%%
%%%%%%%%%%%%%%%%%%%%%%%%%%%%%%%%%%%%%%

\subsection{The real-line case} 
The equations (BO), (CS) and (Bu) can also be considered on the real line, i.e. $x\in\bbR$. The qualitative picture of Table~\ref{tab:x1} still applies and, broadly speaking, the phenomena of singularity formation remain analogous to the unit-circle case. Again, the equations are integrable; the difference is that the Lax operator now acts in the Hardy space of \emph{the upper half-plane}. In place of the powers of $S$ here we have the Beurling--Lax semigroup of shifts, parameterised by a continuous parameter. 
In place of the commutation relations \eqref{eq:x13a}, the key role is played by the commutation with the infinitesimal generator of the Beurling--Lax semigroup. This infinitesimal generator is unbounded. 

Furthermore, in the unit-circle case the explicit formula \eqref{eq:x8} involves projection onto constants $f\mapsto\jap{f,\1}$. The natural substitute for this functional in the real-line case is also unbounded. 

These issues introduce another level of technical complexity to the real-line problem. This is why here we restrict ourselves to the simpler unit-circle case. Nevertheless, the approach of this paper can be adapted to the real line, with similar conclusions; we do not pursue this here. For the equations on the line, we refer to \cite{G1, G2, GEMS, GL, KLV1, HK, KLV2}, and, for a different approach based on modulation theory, to \cite{JK, KKK, KK,JKKK}.

\subsection{The cubic Szeg\H{o} equation}
The cubic Szeg\H{o} equation on the unit circle is 
\[
\ii\partial_t u=\Pi(\abs{u}^2u),
\]
where $u=u(t,x)$ with $u\in L^2_+(\bbT)$ (there is a real-line version as well). It was introduced in \cite{GG00} as a model equation for evolution PDEs displaying some lack of dispersion.
The cubic Szeg\H{o} equation possesses a Lax pair structure, discovered in \cite{GG00} and completed in \cite{GG12}. The Lax operator $L_u$ is a \emph{Hankel operator} with the symbol $u$. (In fact, there are two Lax pairs, involving two Hankel operators.) 

An explicit formula of the type \eqref{eq:x8} was established in \cite{GG1} (see also \cite{GP2} for the real-line version). It has the same overall structure but instead of a single factor $\ee^{\ii t\calL_{u_0}}$ it involves two factors, corresponding to two Lax operators. Using this formula, global well-posedness on $L^2_+(\bbT)$ has been established for the cubic Szeg\H{o} equation in \cite{GP1}. One can also combine the arguments of \cite{GP1} and of this paper to prove that the corresponding operator $\calU(t)$ is always unitary. 

We decided not to include the detailed analysis of the cubic Szeg\H{o} equation in this paper for two reasons: (i) the formula for $\calU(t)$ is slightly more complicated; (ii) the commutation relations for the Lax operator with $S$ have a different nature, and so the argument for proving the unitarity of $\calU(t)$ is quite different. 

Historically, the cubic Szeg\H{o} equation was the first equation where the explicit formula of the type \eqref{eq:x8} was discovered. Moreover, a key component of the construction discussed here (i.e. considering the commutation relations with respect to the Wold decomposition of $\Sigma$) was developed by the present authors in \cite{GP1} (see also a precursor in \cite{GPT}). 

\subsection{The half-wave maps equation}
The half-wave maps (HWM) equation on the unit circle is 
\[
\partial_t u=u\times\abs{D}u,
\]
where $u$ is a vector-valued map with values in the unit sphere, i.e. $u:\bbR\times\bbT\to\bbS^2$. It was introduced independently in \cite{LS,ZS}, motivated by the theory of half-harmonic maps and by connections with integrable Calogero--Moser spin systems. 
The equation can be rephrased in matrix-commutator form 
\[
\partial_t \bu=-\frac{\ii}{2}[\bu,\abs{D}\bu],
\]
where $\bu$ is the matrix 
\[
\bu=\begin{pmatrix}u_3& u_1-\ii u_2\\u_1+\ii u_2& -u_3\end{pmatrix}
\]
satisfying the algebraic constraints
\[
\bu^*=\bu, \quad \bu^2=I_{2\times2}, \quad \Tr \bu(t,\cdot)=0. 
\]
This matrix form of the equation possesses a Lax pair structure \cite{GL2,GL3}, where the Lax operator acts on a \emph{vector-valued} Hardy space $L^2_+(\bbT;\bbC^2)$. As a consequence of this, in \cite{GL1} an explicit formula of the type \eqref{eq:x8} was derived and global well-posedness in the critical energy space $H^{1/2}$ was proved. The proof involves showing that the corresponding operator $\calU(t)$ is unitary at all times. 

The Lax operator of (HWM) is a Toeplitz operator $T_{\mathbf u}$. 
The algebraic condition $\bu^2=I_{2\times2}$ forces the spectrum of $T_{\mathbf u}$ to be pure point and sets (HWM) apart from (Bu). In any case, by exploiting the commutation relations with the shift operator, combined with certain matrix algebra, the unitarity of $\calU(t)$ is established in \cite{GL1}. 

Historically, the role of (HWM) was in establishing the \emph{stability principle} (Proposition~\ref{prp:z2}) in \cite{GL1}, which is a crucial ingredient in the proof of the conservation of energy for the solution given by $\calU(t)\Pi {\mathbf u_0}$.

\appendix

%%%%%%%%%%%%%%%%%%%%%%%%%%%%%%%%%%%%%
\section{Proof of the dimension estimate (Theorem~\ref{thm:a1})}\label{sec:a3}
%%%%%%%%%%%%%%%%%%%%%%%%%%%%%%%%%%%%%
We recall that the operators $\Delta$ and $V$ are defined by 
\[
V=L\Sigma-\Sigma L\quad \text{ and }\quad 
\Delta=\Sigma^*L\Sigma-L=\Sigma^*V;
\]
by hypothesis (2) of Theorem~\ref{thm:a1}, $V$ is bounded. We note that the shift $L\mapsto L-cI$ does not affect the definitions of $V$ and $\Delta$. 
Thus, without loss of generality, we assume below that $L\geq0$. We also use the shorthand notation
\[
R_s=(L+sI)^{-1}, \quad s>0;
\]
we have $0\leq R_s\leq s^{-1}I$. We recall that $a>0$ is the parameter from the statement of the theorem. 

\begin{lemma}[Resolvent identities]
\label{lma:a1}
For all $s>0$, we have
\begin{align}
\Sigma^*R_s\Sigma=&R_{s+a}+\Sigma^*R_s(a\Sigma-V)R_{s+a},
\label{eq:a5}
\\
\Sigma^*R_s\Sigma=&R_{s+a}+R_{s+a}\Sigma^*(a\Sigma-V)R_{s+a}
\notag
\\
&+R_{s+a}(a\Sigma^*-V^*)R_s(a\Sigma-V)R_{s+a}.
\label{eq:a6}
\end{align}
\end{lemma}
\begin{proof}
We write the definition of $V$ as 
\[
\Sigma L=L\Sigma-V.
\]
Adding $(s+a)\Sigma$ to both sides, we find
\[
\Sigma(L+s+a)=(L+s)\Sigma+(a\Sigma-V).
\]
Multiplying by $R_s$ on the left and by $R_{s+a}$ on the right gives
\begin{equation}
R_s\Sigma=\Sigma R_{s+a}+R_s(a\Sigma-V)R_{s+a}.
\label{eq:a7}
\end{equation}
Multiplying by $\Sigma^*$ on the left and using $\Sigma^*\Sigma=I$, we obtain \eqref{eq:a5}.

Take the adjoints in \eqref{eq:a7} and multiply on the right by $(a\Sigma-V)R_{s+a}$:
\[
\Sigma^*R_s(a\Sigma-V)R_{s+a}
=
R_{s+a}\Sigma^*(a\Sigma-V)R_{s+a}
+
R_{s+a}(a\Sigma^*-V^*)R_s(a\Sigma-V)R_{s+a}.
\]
Substituting this into the right-hand side of \eqref{eq:a5}, we arrive at \eqref{eq:a6}. 
\end{proof}

In the next lemma we iterate the identity \eqref{eq:a6}, converting it into a series, and compress it onto $\calH_{\rm unit}$. 

\begin{lemma}[Resolvent series]
\label{lma:a2}
For all $s>0$, we have 
\begin{equation}
P_{\rm unit}R_sP_{\rm unit}
=
P_{\rm unit}\left(
\sum_{n=1}^\infty
\Sigma^nR_{s+an}Q_{s+a(n-1)}R_{s+an}(\Sigma^*)^n\right)P_{\rm unit},
\label{eq:a8}
\end{equation}
where 
\begin{equation}
Q_s=\Sigma^*(a\Sigma-V)+(a\Sigma-V)^*R_s(a\Sigma-V). 
\label{eq:a9}
\end{equation}
\end{lemma}
\begin{proof}
First, using our notation $Q_s$, we write \eqref{eq:a6} as
\[
\Sigma^*R_s\Sigma=R_{s+a}Q_sR_{s+a}+R_{s+a}.
\]
Let us compress the last identity onto $\calH_{\rm unit}$ and multiply by $\Sigma$ on the left and by $\Sigma^*$ on the right. Since $\Sigma$ commutes with $P_{\rm unit}$ and is unitary on $\calH_{\rm unit}$, we obtain
\[
P_{\rm unit}R_sP_{\rm unit}
=
P_{\rm unit}\bigl(
\Sigma R_{s+a}Q_sR_{s+a}\Sigma^*
+\Sigma R_{s+a}\Sigma^*\bigr)P_{\rm unit}.
\]
Iterating $N$ times gives
\begin{align*}
P_{\rm unit}R_sP_{\rm unit}
=&
P_{\rm unit}\left(
\sum_{n=1}^N
\Sigma^n R_{s+an}Q_{s+a(n-1)}R_{s+an}(\Sigma^*)^n\right)P_{\rm unit}
\\
&+
P_{\rm unit}\Sigma^NR_{s+aN}(\Sigma^*)^NP_{\rm unit}.
\end{align*}
Since $\norm{R_s}\leq 1/s$, the last term goes to zero as $N\to\infty$, and we obtain \eqref{eq:a8}.
\end{proof}

\begin{proof}[Proof of Theorem~\ref{thm:a1}]
We use the shorthand $V_a=a\Sigma-V$. By $\Delta=\Sigma^*V$ and $\Sigma^*\Sigma=I$, we have $\Sigma^*V_a=aI-\Delta$, and so our assumption \eqref{eq:a12} gives
\[
\Sigma^* V_a\leq K,
\]
and therefore for the operator $Q_s$ in \eqref{eq:a9} we find
\[
Q_s\leq K+\norm{V_a}^2\norm{R_s}I
\leq
K+\left(\norm{V_a}^2/s\right)I.
\]
Using this in \eqref{eq:a8}, we find
\begin{align*}
P_{\rm unit}R_sP_{\rm unit}
\leq&
P_{\rm unit}\left(
\sum_{n=1}^\infty
\Sigma^nR_{s+an}KR_{s+an}(\Sigma^*)^n\right)P_{\rm unit}
\\
&+
\norm{V_a}^2
P_{\rm unit}\left(
\sum_{n=1}^\infty
\frac{\Sigma^nR_{s+an}^2(\Sigma^*)^n}{(s+a(n-1))}
\right)P_{\rm unit}.
\end{align*}
The idea is to take the trace of this relation, multiply it by $s$ and send $s\to\infty$. But since a priori we do not know if the traces are finite, it is simpler to organise this calculation as follows. Let $f_m$, $m=1,\dots,M$ (with $M$ finite) be orthonormal elements in $\calH_{\rm unit}$. Let us evaluate the quadratic form of the last inequality on $f_m$ and sum over $m$. 
We estimate each of the two terms on the right-hand side as follows:
\begin{align*}
\sum_{m=1}^M &\jap{\Sigma^nR_{s+an}KR_{s+an}(\Sigma^*)^nf_m,f_m}
\\
&\leq
\Tr\bigl(\Sigma^nR_{s+an}KR_{s+an}(\Sigma^*)^n\bigr)
\\
&=
\Tr(R_{s+an}KR_{s+an})\leq \norm{R_{s+an}}^2\Tr K\leq \Tr K/(s+an)^2,
\end{align*}
and 
\[
\jap{\Sigma^nR_{s+an}^2(\Sigma^*)^nf_m,f_m}
\leq\norm{R_{s+an}^2}\leq (s+an)^{-2}.
\]
Putting this together, we obtain 
\begin{equation}
\sum_{m=1}^M\jap{R_sf_m,f_m}
\leq
\Tr K\sum_{n=1}^\infty \frac1{(s+an)^{2}}
+
M\sum_{n=1}^\infty\frac{\norm{V_a}^2}{(s+an)^2(s+a(n-1))}.
\label{eq:a9a}
\end{equation}
Let us multiply this by $s$ and send $s\to\infty$. Since $sR_s\to I$ in the strong operator topology, for the left-hand side we have
\[
\lim_{s\to\infty}s\sum_{m=1}^M\jap{R_sf_m,f_m}=M.
\]
For the right-hand side we use the elementary fact that
\[
\sum_{n=1}^\infty (s+an)^{-2}=\frac1{as}+O(1/s^2), \quad s\to\infty,
\]
and the second sum on the right-hand side of \eqref{eq:a9a} is $O(1/s^2)$. Putting this together, we find 
\[
M\leq\Tr K/a.
\]
Since $M\leq\dim\calH_{\rm unit}$ is arbitrary, this gives the required estimate \eqref{eq:a11}. 
\end{proof}

\end{document}